\documentclass[11pt]{article}
\usepackage[a4paper,margin=25mm]{geometry}
\usepackage{amsmath,amssymb,amsthm,mathrsfs,mathtools,booktabs,microtype}
\pdfmapfile{+lm.map}
\pdfmapfile{+cm.map}
\pdfmapfile{+symbols.map}
\pdfmapfile{+rsfs.map}
\usepackage[T1]{fontenc}
\usepackage{lmodern}
\usepackage{xcolor,tikz,float,caption}
\usepackage[colorlinks=true,linkcolor=blue!45!black,urlcolor=blue!45!black,citecolor=blue!45!black]{hyperref}
\newtheorem{theorem}{Theorem}[section]
\newtheorem{proposition}[theorem]{Proposition}
\newtheorem{lemma}[theorem]{Lemma}
\newtheorem{corollary}[theorem]{Corollary}
\theoremstyle{remark}

\newcommand{\E}{\mathbb E}
\newcommand{\Pp}{\mathbb P}
\newcommand{\Ent}{\operatorname{Ent}}

\newcommand{\TV}{\mathrm{TV}}

\newcommand{\II}{\mathscr I}
\newcommand{\EE}{\mathcal E}

\DeclareMathOperator{\Proj}{Proj}
\allowdisplaybreaks
\title{Cutoff for random transpositions on Dyck paths}
\author{%
Yiming Chen\thanks{Yiming is supported by the National Key R\&D
Program of China (No.~2023YFA1010101).}\\
\small Peking University (PKU)
\and
Yuval Peres\thanks{Yuval Peres acknowledges support from the National
Natural Science Foundation of China through its Research Fund for
International Scientists (grant no.~W2531011).}\\
\small BIMSA
}
\date{November 2026}
\hypersetup{pdftitle={A linear cutoff window for random transpositions on Dyck paths},pdfauthor={Yiming Chen and Yuval Peres}}
\begin{document}
\maketitle
\begin{abstract}
Choose two steps of a Dyck path uniformly and exchange them, unless the
exchange would make the path go below zero. For paths of length $2n$, we
prove that this chain has total-variation cutoff at $\tfrac n2\log n$,
with a window of \(O(n)\). The midpoint height gives the lower bound.
For the upper bound, we compare the chain with independent steps that
keep a decaying bias toward the initial path, conditioned to remain a
Dyck path. We use isotonic regression to bound the contribution of rejected exchanges.
Convolution of the associated variational functional with a product Laplace
density yields a uniform relative entropy bound at the cutoff time. We also determine the exact spectral gap, $1/(2n)$ for $n\ge2$,
resolving a conjecture of Najmias and Tetali~\cite{NT26}.
For $n\ge3$, we show that the eigenspace at the gap is
two-dimensional.

\end{abstract}

\section{Introduction}\label{sec:main}

A Dyck path of length $2n$ starts at height zero, takes $n$ up-steps
and $n$ down-steps, and never goes below zero. We identify it with a word
$\omega=(\omega_1,\ldots,\omega_{2n})\in\{-1,1\}^{2n}$ and write
\[\mathcal D_n=\{\omega:H_j(\omega)\ge0\ (0\le j\le2n),\ H_{2n}(\omega)=0\},
\]
where $H_j(\omega)=\sum_{i=1}^j\omega_i,$ there are $C_n=(n+1)^{-1}\binom{2n}{n}$ such paths.

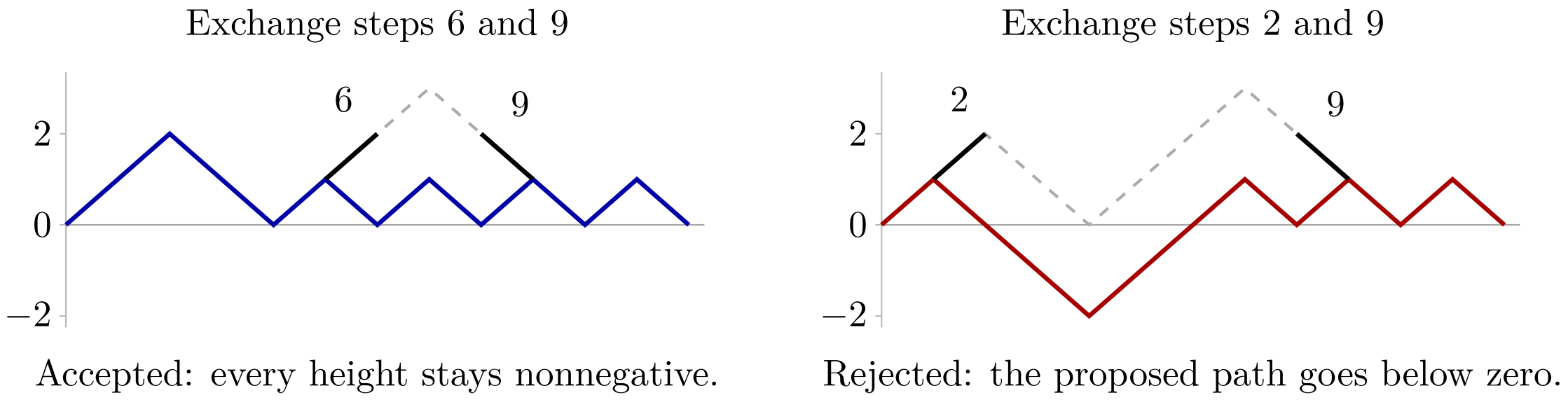
\begin{figure}[H]
\centering
\begin{tikzpicture}[x=.49cm,y=.43cm,font=\small]
\begin{scope}
\node[anchor=south] at (6,3.7) {Exchange steps $6$ and $9$};
\draw[gray!55] (0,-2.25)--(0,3.35);
\draw[gray!70] (0,0)--(12.3,0);
\foreach \h in {-2,0,2} {\draw[gray!55] (-.12,\h)--(0,\h) node[left,black] {$\h$};}
\draw[gray!65,dashed,line width=.8pt] (0,0)--(1,1)--(2,2)--(3,1)--(4,0)--(5,1)--(6,2)--(7,3)--(8,2)--(9,1)--(10,0)--(11,1)--(12,0);
\draw[blue!65!black,line width=1.2pt] (0,0)--(1,1)--(2,2)--(3,1)--(4,0)--(5,1)--(6,0)--(7,1)--(8,0)--(9,1)--(10,0)--(11,1)--(12,0);
\draw[line width=1.25pt] (5,1)--(6,2) (8,2)--(9,1);
\node at (5.35,2.75) {$6$}; \node at (8.75,2.65) {$9$};
\node[anchor=north] at (6,-2.65) {Accepted: every height stays nonnegative.};
\end{scope}
\begin{scope}[xshift=7.7cm]
\node[anchor=south] at (6,3.7) {Exchange steps $2$ and $9$};
\draw[gray!55] (0,-2.25)--(0,3.35);
\draw[gray!70] (0,0)--(12.3,0);
\foreach \h in {-2,0,2} {\draw[gray!55] (-.12,\h)--(0,\h) node[left,black] {$\h$};}
\draw[gray!65,dashed,line width=.8pt] (0,0)--(1,1)--(2,2)--(3,1)--(4,0)--(5,1)--(6,2)--(7,3)--(8,2)--(9,1)--(10,0)--(11,1)--(12,0);
\draw[red!65!black,line width=1.2pt] (0,0)--(1,1)--(2,0)--(3,-1)--(4,-2)--(5,-1)--(6,0)--(7,1)--(8,0)--(9,1)--(10,0)--(11,1)--(12,0);
\draw[line width=1.25pt] (1,1)--(2,2) (8,2)--(9,1);
\node at (1.5,2.75) {$2$}; \node at (8.75,2.65) {$9$};
\node[anchor=north] at (6,-2.65) {Rejected: the proposed path goes below zero.};
\end{scope}
\end{tikzpicture}
\caption{The dashed path is the same in both panels. Exchanging an up-step
at $i$ with a down-step at $j>i$ lowers precisely the heights
$H_i,\ldots,H_{j-1}$ by two. The solid line shows the proposed path.
On the right the proposal is rejected, so the chain stays at the dashed path.}
\label{fig:exchanges}
\end{figure}

Consider the following Markov chain. Choose two positions independently
and uniformly from $\{1,\ldots,2n\}$. Exchange their steps if the result
is a Dyck path; otherwise leave the path unchanged. Equal positions and
equal steps also leave the path unchanged. Every proposal counts as one
step of the chain. Figure~\ref{fig:exchanges} shows two proposals from the
same path.

Write $K_n$ for its transition matrix and $\pi_n$ for the uniform measure
on $\mathcal D_n$. $K_n$ is reversible with respect to
$\pi_n$, irreducible and lazy.
For probability measures on a finite set, we write
\[d_n(k)=\max_{\omega\in\mathcal D_n}
              \|K_n^k(\omega,\cdot)-\pi_n\|_{\TV},
\]
where $\|\mu-\nu\|_{\TV}=\frac12\sum_x|\mu(x)-\nu(x)|$ is the total variation distance. The mixing time is defined as
$t_{\mathrm{mix}}^{(n)}(\varepsilon)=\min\{k:d_n(k)\le\varepsilon\}$.
The following theorem locates the cutoff within a window of \(O(n)\).

\begin{theorem}\label{thm:main}
Let $a_n=\tfrac n2\log n$, then we have
\begin{align}
 \lim_{c\to\infty}\limsup_{n\to\infty}d_n(\lfloor a_n+cn\rfloor)&=0,
 \label{eq:main-upper}\\
 \lim_{c\to\infty}\liminf_{n\to\infty}d_n(\lfloor a_n-cn\rfloor)&=1.
 \label{eq:main-lower}
\end{align}
In particular, for each fixed $0<\varepsilon<1$,
\[
 t_{\mathrm{mix}}^{(n)}(\varepsilon)
       =\frac n2\log n+O_\varepsilon(n).
\]
\end{theorem}

We also determine the exact spectral gap and its eigenspace. 

\begin{theorem}
\label{thm:exact-gap}
For every $n\ge2$, the smallest positive eigenvalue of $I-K_n$
is $1/(2n)$. The corresponding eigenspace is spanned by the functions $\psi_L(\omega)=\frac{\omega_2-\omega_3}{2},$ and $\psi_R(\omega)=\frac{\omega_{2n-2}-\omega_{2n-1}}{2},$ $\omega\in\mathcal D_n.$ This eigenspace is 2-dimensional when \(n\ge 3\) and 1-dimensional when \(n=2\).

\end{theorem}




\subsection{History and related work}\label{subsec:history}

Random walks on Catalan objects have been studied through paths, trees,
triangulations, and matchings.  McShine and Tetali~\cite{mcshine-tetali} used comparison with walks on
Catalan paths to obtain a polynomial mixing bound for diagonal flips in a
convex polygon. 
Wilson's analysis~\cite{wilson} of adjacent exchanges on lattice paths gives
an $O(n^3\log n)$ upper bound that also applies when the paths are constrained
to stay above a wall. For related results on mixing times of constrained Markov chains
and lattice path dynamics, see~\cite{dm14,cp-censoring, lacoin,yang}.


Legal transpositions on Dyck paths correspond to basis exchanges in a matroid. Ardila~\cite[Theorem~2.1]{ardila} showed that the sets of up-step
positions of Dyck paths are the bases of a matroid, now called the Catalan
matroid. Cohen, Tetali, and Yeliussizov~\cite{cty} showed that lattice path
matroids are balanced and used the log-Sobolev inequality for
balanced matroids \cite{js02} to establish an $O(n^2\log n)$ upper bound on
the mixing time of the Dyck random transposition chain. They also proved an $\Omega(n)$ lower bound, leaving open the
correct order of the mixing time. Cohen~\cite{cty}\cite[Conjecture~2.12]{cohen-thesis} subsequently
conjectured that the mixing time of this chain is
$\Theta(n\log n)$. For general results on matroid log-concavity and mixing times
of matroid down-up walks, we refer to~\cite{mason,cgm,anari-tight}.

An AI-assisted proof candidate posted in Ian Pitchford's
GitHub repository in September 2026~\cite{dyck-candidate} claims that the mixing time of $K_n$
is $\Theta(n\log n)$ and gives a lower bound of
$(n/2)\log n-O(n)$.
Najmias and Tetali \cite{NT26} also proved $\Theta(n\log n)$ mixing
for the random transposition chain with uniformly chosen
distinct unordered pairs. For the unit-rate exchange
Laplacian, they established
\[
\frac{n+6}{6n^2}\leq \operatorname{gap}(K_n)\leq \frac{1}{2n},
\qquad n\ge3.
\]
They conjectured that the upper bound is attained for every
$n\geq 2$ and left the cutoff problem open.
Theorem~\ref{thm:main} establishes cutoff at $(n/2)\log n$ with an
$O(n)$ window,
while Theorem~\ref{thm:exact-gap} resolves their exact gap
conjecture.


\section{Preliminaries}
\label{sec:preliminaries}

We introduce the notation and basic results in this section. For vectors, $|x|$ and $x\odot y$ denote coordinatewise
absolute value and multiplication, respectively.
For an index set $I$, write $S_I(z)=\sum_{i\in I}z_i$.
We write $\operatorname{Proj}_{\mathcal A}$ for the
Euclidean projection onto $\mathcal A$.


\subsection{Poissonization and interior coordinates}
\label{subsec:preliminaries-chain}

Write $\omega\sim\eta$ if two distinct Dyck paths differ by a legal
exchange of opposite increments. Poissonizing the chain at rate $2n^2$, the generator and semigroup are
$G_n=2n^2(K_n-I)$ and $P_t=e^{tG_n}$. Then
$G_nF(\omega)=\sum_{\eta\sim\omega}(F(\eta)-F(\omega))$.
Equivalently, for each $t\ge0$,
\[
P_t=e^{-2n^2t}\sum_{j=0}^{\infty}\frac{(2n^2t)^j}{j!}K_n^j
    =\mathbb E[K_n^J],\qquad J\sim\operatorname{Pois}(2n^2t).
\]
The continuous-time cutoff location is $T_n=\frac{\log n}{4n}$. For $n\geq2$, the first and last increments of every Dyck
path are fixed. Deleting them gives a bijection between
Dyck paths of length $2n$ and the set
\[
E_m=
\left\{
x\in\{-1,1\}^{N}:
\sum_{i=1}^{N}x_i=0,\quad
\sum_{i=1}^{2j}x_i\geq0\quad(1\leq j<m)
\right\},
\]
where $m=n-1$ and $N=2m$. Note that the original path constraint requires every prefix
sum of the interior word to be at least $-1$.
By parity, it suffices to impose nonnegativity at even
positions. Therefore, legal transpositions and their
transition rates are preserved. We use the same notation
$K_n,G_n,P_t,\pi_n$ for the corresponding operators and
stationary measure on $E_m$, and write $x\sim y$ for
adjacent states in $E_m$.


If $P_n^{\mathrm{NT}}$ denotes the discrete transition matrix
in \cite{NT26}, then
\[
K_n=\frac{1}{2n}I+
    \frac{2n-1}{2n}P_n^{\mathrm{NT}}.
\]


\subsection{Entropy and reversible chains}
\label{subsec:preliminaries-entropy}

We introduce some basic facts about relative entropy and
reversible Markov chains; see~\cite{bobkov-tetali,lpw}. For a probability measure $\nu$ on a finite set, write
$\nu(f)=\sum_x\nu(x)f(x)$,
$\langle f,g\rangle_\nu=\nu(fg)$,
$\|f\|_{p,\nu}=\nu(|f|^p)^{1/p}$ for $1\le p<\infty$, and
$\operatorname{Var}_\nu(f)=\nu(f^2)-\nu(f)^2$. For nonnegative $f$ with $\nu(f)<\infty$, define
\[
\operatorname{Ent}_\nu(f)
=\nu(f\log f)-\nu(f)\log\nu(f),
\]
with $0\log 0=0$. The
relative entropy of $\mu,\nu$ is defined as
\[
D(\mu\|\nu)=\sum_x\mu(x)\log\frac{\mu(x)}{\nu(x)}.
\]


For every bounded real functions $g$, \cite{bobkov-tetali,lpw} gives
\begin{equation}
\mu(g)\le D(\mu\|\nu)+\log\nu(e^g).
\label{eq:mu-bound}
\end{equation}

Let $Q$ be a continuous-time generator on a finite state space, reversible
with respect to a strictly positive law $\nu$. Its off-diagonal rates are nonnegative,
its row sums vanish, and $\nu(x)Q(x,y)=\nu(y)Q(y,x)$.
Its Dirichlet form and entropy dissipation are
\[
\begin{aligned}
\mathcal E_Q(f,g)
&=-\langle f,Qg\rangle_\nu
 =\frac12\sum_{x,y}\nu(x)Q(x,y)
   (f(y)-f(x))(g(y)-g(x)),\\
\II_Q(f)&=\mathcal E_Q(f,\log f),\qquad f>0.
\end{aligned}
\]
If $f_s=e^{sQ}f$ and $\nu(f)=1$, then
$\frac{d}{ds}\operatorname{Ent}_\nu(f_s)=-\II_Q(f_s)$.

\subsection{Entropy inequalities}
\label{subsec:preliminaries-inequalities}

For a generator $L$ reversible
with respect to $\nu$, a positive density $f=\mu/\nu$, and a real function
$V$, define the rate of squared changes of $V$ by
\[
 \Gamma_L(V)(x)=\sum_yL(x,y)[V(y)-V(x)]^2.
\]
Then
\begin{equation}\label{eq:reversible-cauchy-schwarz}
 |\E_\mu LV|^2\le\tfrac12\II_L(f)\E_\mu\Gamma_L(V).
\end{equation}

By reversibility, $\E_\mu LV=-\mathcal E_L(f,V)$ and
\[
\E_\mu\Gamma_L(V)
=\frac12\sum_{x\ne y}\nu(x)L(x,y)
(f(x)+f(y))(V(y)-V(x))^2.
\]
Applying Cauchy--Schwarz and using $\frac{(a-b)^2}{a+b}
\leq\frac12(a-b)(\log a-\log b),$ for $a,b>0,$ we obtain
\begin{align*}
|\E_\mu LV|^2
&\leq \frac12\E_\mu\Gamma_L(V)
\sum_{x\ne y}\nu(x)L(x,y)
\frac{(f(y)-f(x))^2}{f(x)+f(y)}\\
&\leq \frac12\II_L(f)\E_\mu\Gamma_L(V).
\end{align*}

We also use Pinsker's inequality:
\begin{equation}\label{eq:pinsker}
\|\mu-\nu\|_{\mathrm{TV}}^2
\leq\tfrac12D(\mu\Vert\nu).
\end{equation}

%

\section{The lower bound}\label{sec:lower}

We prove \eqref{eq:main-lower} by considering the midpoint
height of the chain started from the highest path. By the reflection principle, the number of nonnegative paths
of length $r$ from zero to $h$ is
\[
 b(r,h)=\binom r{(r-h)/2}-\binom r{(r-h)/2-1}
       =\frac{h+1}{r+1}\binom{r+1}{(r-h)/2},
\]
with $b(r,h)=0$ for inadmissible heights or parities.
For a path sampled from $\pi_n$, if $r=2n-j$, we have
\[
 \Pp_{\pi_n}(H_{j+1}=h+1\mid H_j=h)
 =\frac{b(r-1,h+1)}{b(r,h)}
 =\frac{(h+2)(r-h)}{2r(h+1)}.
\]
Consequently,
\[
 \E_{\pi_n}[H_{j+1}-H_j\mid H_j=h]
 \leq\frac{1}{h+1},
\]
and hence
\[
 \E_{\pi_n}[H_{j+1}^2-H_j^2\mid H_j=h]
 \leq 1+\frac{2h}{h+1}\leq3.
\]
Summing over $0\leq j<n$ gives
\begin{equation}\label{eq:closure-stationary-midpoint}
 \E_{\pi_n}H_n^2\leq3n.
\end{equation}

Now start the chain from the highest path and let $Y_k$
be the midpoint height after $k$ steps, with
$\mathcal F_k$ the natural filtration.
A free transposition changes the midpoint height
only if one position is chosen in each half of the path with probability $1/2$, thus the conditional
expected change is $-2Y_{j-1}/n$.
Since every exchange that increases the midpoint height
is legal, we obtain
\[
 \E[Y_j\mid\mathcal F_{j-1}]
 \geq (1-1/n)Y_{j-1}.
\]
Let $\xi_j=Y_j-\E[Y_j\mid\mathcal F_{j-1}]$.
Since $Y_0=n$, iteration gives
\[
 Y_k\geq n(1-1/n)^k
 +\sum_{j=1}^k(1-1/n)^{k-j}\xi_j.
\]
As $|Y_j-Y_{j-1}|\leq2$, we have
$\E[\xi_j^2\mid\mathcal F_{j-1}]\leq4$.
By orthogonality of the martingale differences,
\begin{equation}\label{eq:closure-midpoint-variance}
 \E\left[
 \left(\sum_{j=1}^k(1-1/n)^{k-j}\xi_j\right)^2
 \right]
 \leq4\sum_{j=1}^k(1-1/n)^{2(k-j)}
 \leq4n.
\end{equation}

Let $u=n(1-1/n)^k$. By Chebyshev's inequality and
\eqref{eq:closure-stationary-midpoint},
\[
\begin{aligned}
\Pp(Y_k\geq u/2) &\geq 1-\frac{16n}{u^2},\\
\pi_n(H_n\geq u/2) &\leq \frac{12n}{u^2}.
\end{aligned}
\]
It follows that
\begin{equation}\label{eq:input-lower}
 d_n(k)\geq1-\frac{28}{n(1-1/n)^{2k}}.
\end{equation}
For every fixed $c>0$, $n(1-1/n)^{2\lfloor a_n-cn\rfloor}
 \longrightarrow e^{2c},$ and therefore
\[
 \liminf_{n\to\infty}d_n(\lfloor a_n-cn\rfloor)
 \geq1-28e^{-2c}.
\]

\section{De-Poissonization and entropy decay}\label{sec:clock-new}


The upper bound follows from de-Poissonization, a uniform
entropy bound at $T_n$, and a modified log-Sobolev inequality.

\subsection{The continuous-time upper bound}

\begin{theorem}\label{thm:continuous-upper}
There are absolute constants $C,\beta_*>0$ such that, for every $n\ge3$,
\begin{equation}
\sup_{\sigma\in\mathcal D_n}
\bigl\|P_{T_n+s}(\sigma,\cdot)-\pi_n\bigr\|_{\mathrm{TV}}
\le C e^{-\beta_*ns/2},
\qquad s\ge0.
\label{eq:tv-convergence}
\end{equation}
\end{theorem}

\begin{proof}[Proof of \eqref{eq:main-upper} assuming Theorem~\ref{thm:continuous-upper}]
Since $K_n$ is $1/2$-lazy, $Q_n=2K_n-I$ is an irreducible
Markov kernel with stationary law $\pi_n$, and
$K_n=\frac12(I+Q_n)$, $e^{u(Q_n-I)}=P_{u/n^2}$.
For any positive sequence $c_n\to\infty$, taking $s=c_n/(4n)$
in \eqref{eq:tv-convergence} gives
\[
 \sup_{\sigma\in\mathcal D_n}
 \left\|
 e^{(a_n/2+c_nn/4)(Q_n-I)}(\sigma,\cdot)-\pi_n
 \right\|_{\mathrm{TV}}
 \le C e^{-\beta_*c_n/8}
 \longrightarrow0.
\]
Since $\sqrt{a_n/2+c_nn/4}=o(c_nn)$,
\cite[Proposition~3.1(b)]{ChenSaloffCoste2013},
applied with $\delta=1/2$ and an additional time $c_nn/4$,
implies
\[
 d_n\!\left(\left\lceil a_n+\frac34c_nn\right\rceil\right)
 \longrightarrow0.
\]
By monotonicity, $d_n(\lfloor a_n+c_nn\rfloor)\to0$.
Since $c_n\to\infty$ was arbitrary, this proves
\eqref{eq:main-upper}.
\end{proof}

\subsection{A uniform entropy bound}

\subsubsection{A weighted modified log-Sobolev inequality}\label{sec:wmlsi}
Fix \(H\ge 0\) and coefficients \(a_1,\ldots,a_{2n}\in[-H,H]\). For \(x\in\mathcal D_n\), define its weight \(W(x)=e^{\sum_{i=1}^{2n}a_ix_i}\), the normalizing constant \(Z=\sum_{x\in\mathcal D_n}W(x)\), and the corresponding probability measure \(\nu(x)=W(x)/Z\). For $x\sim y$, consider the reversible exchange chains with rates
\[
 M(x,y)=\min\{1,\nu(y)/\nu(x)\}\quad \text{and} \quad
 L(x,y)=\frac{2\nu(y)}{\nu(x)+\nu(y)}.
\]
We first take $f>0$, approximation by $f+\epsilon$ includes $f\ge0$.

\begin{theorem}\label{thm:wmlsi-main}
There is $\beta_H>0$, depending only on $H$, such that for every $n\ge2$ and $f\ge0$,
\begin{equation}\label{eq:wmlsi-main}
 \II_M(f)\ge\beta_H n\Ent_\nu(f).
\end{equation}
The same bound holds with $L$ in place of $M$.
\end{theorem}

The proof is in Appendix~\ref{sec:weighted-proof}. Its consequence for
the moving reference is as follows. For strictly positive probability measures \(\mu,\nu\) on \(\mathcal D_n\), and for \(f=\mu/\nu\), define
\[
B(\mu,\nu)=\sum_{x\in\mathcal D_n}\sum_{y\sim x}
\mu(x)\left[\frac{f(y)}{f(x)}-1-\log\frac{f(y)}{f(x)}\right].
\]

\begin{corollary}\label{cor:wmlsi-reference}
For $\nu_\theta\propto e^{\theta\sigma\cdot x}\pi_n$, $|\theta|\le H$,
\[
 B(\mu,\nu_\theta)\ge\beta_H nD(\mu\Vert\nu_\theta).
\]
Writing $f=\mu/\nu_\theta$ and $d=\tanh(2|\theta|)$, we also have
\begin{equation}\label{eq:wmlsi-production-comparison}
 \II_{L_\theta}(f)\le(1+d)\II_{M_\theta}(f)
                     \le(1+d)B(\mu,\nu_\theta).
\end{equation}
\end{corollary}

\begin{proof}
Let $\phi(r)=r-1-\log r$. On each unordered edge
$\{x,y\}$, since $\phi\ge0$, its contribution to $B$ is at least
\[
k\left[
f(x)\phi\left(\frac{f(y)}{f(x)}\right)
+f(y)\phi\left(\frac{f(x)}{f(y)}\right)
\right]
=k(f(x)-f(y))(\log f(x)-\log f(y)).
\]
where $k=\min\{\nu_\theta(x),\nu_\theta(y)\}$. Thus $B\ge\II_{M_\theta}(f)$. Apply
Theorem~\ref{thm:wmlsi-main} with coefficients
$\theta\sigma_i$ in the interior and zero at the two
forced sites.

For the other comparison, let $r\ge1$ be the larger
endpoint reference weight divided by the smaller.
Then $r\le e^{4|\theta|}$. The ratio of the corresponding
edge weights for $L_\theta$ and $M_\theta$ is
$2r/(1+r)\le1+\tanh(2|\theta|)$.
\end{proof}

\subsubsection{Relative entropy at the cutoff time}

\eqref{eq:tv-convergence} can be derived by 
following bound. Its proof is given in Section~\ref{sec:upper-plan}.

\begin{proposition}\label{prop:entropy-bound}
There is an absolute constant $C$ such that
\begin{equation}\label{eq:main-seed}
 \sup_{n\ge3}\sup_{\omega\in\mathcal D_n}
 D(P_{T_n}(\omega,\cdot)\Vert\pi_n)\le C.
\end{equation}
\end{proposition}

Let $\beta_*>0$ be the zero-field constant in
Theorem~\ref{thm:wmlsi-main}. The zero-field case of
\eqref{eq:wmlsi-main} gives entropy decay at rate $\beta_*n$.
Together with Proposition~\ref{prop:entropy-bound}, this yields, for
every $n\ge3$, $\sigma\in\mathcal D_n$, and $s\ge0$,
\[
\begin{aligned}
 D(P_{T_n+s}(\sigma,\cdot)\Vert\pi_n)
 &\le e^{-\beta_*ns}D(P_{T_n}(\sigma,\cdot)\Vert\pi_n)\\
 &\le C e^{-\beta_*ns}.
\end{aligned}
\]
Pinsker's inequality \eqref{eq:pinsker} now gives
\eqref{eq:tv-convergence}, after adjusting $C$, and proves
Theorem~\ref{thm:continuous-upper}.

It remains to prove Proposition~\ref{prop:entropy-bound}.

\section{Proof of Proposition~\ref{prop:entropy-bound}}\label{sec:upper-plan}

We prove Proposition~\ref{prop:entropy-bound} by comparing the
distribution of the chain with independent
steps that retain a small bias toward their initial values.



%
%
%
%

\subsection{Strategy}\label{subsec:upper-strategy}
Our goal is to bound
$D(P_{T_n}(\sigma,\cdot)\Vert\pi_n)$ uniformly in $n$ and
$\sigma\in E_m$. The decay of the coordinate means under free
transpositions suggests the product reference
\begin{equation}\label{eq:qt-def}
 q_t(x)=2^{-N}\prod_{i=1}^N(1+e^{-Nt}\sigma_i x_i),
 \qquad x\in\{-1,1\}^N,
\end{equation}
which we condition on $E_m$ to obtain $\nu_t=q_t(\cdot\mid E_m)$.
At time $T_n$, the bias $e^{-NT_n}$ is of order $N^{-1/2}$, and
Corollary~\ref{cor:terminal-reference} gives
\[
 D(P_{T_n}(\sigma,\cdot)\Vert\pi_n)
 \le 2D(P_{T_n}(\sigma,\cdot)\Vert\nu_{T_n})+C.
\]
It therefore suffices to bound the relative entropy with respect to
$\nu_{T_n}$.

The weighted modified log-Sobolev inequality
\eqref{eq:wmlsi-main}, through the Metropolis comparison in
Corollary~\ref{cor:wmlsi-reference}, provides entropy contraction at
rate of order $n$. Differentiating the relative entropy gives, for
$t\ge 1/n$ and a sufficiently small absolute constant $c>0$,
\begin{equation}\label{eq:dDdt-bound}
 \frac{d}{dt}D(P_t(\sigma,\cdot)\Vert\nu_t)
 \le -cnD(P_t(\sigma,\cdot)\Vert\nu_t)
 +\sum_{x\in E_m}P_t(\sigma,x)
 \left(
 \frac{G_n\nu_t(x)}{\nu_t(x)}
 -\partial_t\log\nu_t(x)
 \right).
\end{equation}
Since $P_{1/n}(\sigma,\cdot)$ is supported on $E_m$, a
basic estimate \eqref{eq:input-entropy} gives
\[
 D(P_{1/n}(\sigma,\cdot)\Vert\nu_{1/n})
 \le D(P_{1/n}(\sigma,\cdot)\Vert q_{1/n})
 =O(\log^4 n).
\]
A contraction rate of order $n$ therefore reduces the contribution
of this initial entropy at $T_n$ to
$O(e^{-cn(T_n-1/n)}\log^4 n)=o(1)$.
It remains to consider the accumulated error in
\eqref{eq:dDdt-bound}, while preserving a contraction rate of
order $n$.

Using the product form of $q_t$ and separating the rejected
exchanges, we can write the error in \eqref{eq:dDdt-bound}
explicitly as
\[
\begin{aligned}
 \frac{G_n\nu_t(x)}{\nu_t(x)}-\partial_t\log\nu_t(x)
 &=
 \frac{e^{-2Nt}}{(1-e^{-2Nt})^2}
 (\sigma\cdot x-Ne^{-Nt})^2\\
 &\quad-
 \sum_{\substack{1\le i<j\le N\\x^{ij}\notin E_m}}
 \left(\frac{q_t(x^{ij})}{q_t(x)}-1\right)\\
 &\quad+\frac{d}{dt}\log q_t(E_m).
\end{aligned}
\]
Here $x^{ij}$ is obtained by interchanging $x_i$ and $x_j$.
We absorb the normalization term by subtracting
$\log\frac{q_t(E_m)}{2^{-N}|E_m|}$ from the relative entropy.
By Lemma~\ref{lem:normalization-new}, this correction is
nonnegative and is $O(1)$ at $T_n$.

The zeros of the even prefix sums partition the coordinates
into intervals $(l,r]$. A rejected exchange swaps an up-step
in one interval with a down-step in a later interval.
Thus an up-step in $(l,r]$ has $(N-r)/2$ rejected partners,
and a down-step has $l/2$.
Expanding the ratios using~\eqref{eq:qt-def} and collecting
the terms linear in $\sigma_i x_i-e^{-Nt}$ gives
\[
\frac{e^{-Nt}}{1-e^{-2Nt}}
\left[
\sigma\cdot b(x)
+\sum_{i=1}^N D_i(x)(\sigma_i x_i-e^{-Nt})
\right],
\]
where $D_i(x)=(N-r+l)/2$ and $b_i(x)=(N-r-l)/2$
for $i\in(l,r]$.

%
Lemma~\ref{lem:preliminary-fluctuations} bounds all the quadratic
contributions by $CN e^{-Nt}\log^3(n+1)$.
Using~\eqref{eq:input-FD}, we subtract $c_tF_D(t)$
from the entropy, where $c_t=e^{-Nt}/(1-e^{-2Nt})$.
The error at $T_n$
is bounded above by $o(1)$.
Moreover, $c_{T_n}F_D(T_n)=o(1)$, and the corrected
initial entropy remains $O(\log^4 n)$.


It remains to estimate the expectation of $\frac{e^{-Nt}}{1-e^{-2Nt}}\sigma\cdot b(x).$ We use isotonic regression to fit $e^{-Nt}\sigma-x$ by a
decreasing vector of sum zero, constant on each coordinate
pair $(2i-1,2i)$. The expected squared norm of the fit is
$O(1+\log(1+Ne^{-2Nt}))$ (Theorem~\ref{thm:dynamic-energy}).

We impose the additional constraint that the fitted coordinates
lie in $[-e^{-Nt},e^{-Nt}]$.
Convolving the map
$x\mapsto\Phi_{e^{-Nt}}(e^{-Nt}\sigma-x)$,
with $\Phi_A$ defined in \eqref{eq:PhiA-def},
against the product Laplace density gives $V_{e^{-Nt}}(x)$.
Corollary~\ref{cor:coverage-conormal} gives an upper bound for
$ce^{-Nt}\sigma\cdot b(x)$ in terms of the bounded isotonic
fit after Laplace averaging.
Using Theorem~\ref{thm:dynamic-energy} to deal with the
expectation, we substitute the bound for $\sigma\cdot b(x)$
into the linear contribution of the rejected exchanges.
These estimates yield that, at the cutoff time
(see Section~\ref{sec:closure}):
\begin{equation}\label{eq:strategy-terminal-estimate}
D(P_{T_n}(\sigma,\cdot)\Vert\nu_{T_n})
\le C+CN\int_{1/n}^{T_n}e^{-cn(T_n-t)}
[1+\log(1+Ne^{-2Nt})]\,dt.
\end{equation}
Since $Ne^{-2NT_n}=O(1)$, we have
\[
1+\log(1+Ne^{-2Nt})
\le C[1+n(T_n-t)].
\]
Thus,
\[
CN\int_0^\infty e^{-cnu}(1+nu)\,du=O(1).
\]

\subsection{Drift and preliminary entropy bounds}\label{sec:inputs}

Let $(X_t)_{t\ge0}$ be the chain with generator $G_n$
started from $\sigma\in E_m$, and write
$\mu_t=P_t(\sigma,\cdot)$, $v(t)=\min\{Nt,1\}$.

\subsubsection{Dynamical and geometric preliminaries}

\paragraph{Drift decomposition}
Group the coordinates into pairs $(2j-1,2j)$, $1\le j\le m$.
The zeros of the even prefix sums partition the pairs into
components $(a,b]$, each corresponding to an
interval $I=\{2a+1,\ldots,2b\}$.
A lowering transposition is rejected when its
two coordinates belong to different components, whereas
raising transpositions are always legal.

Each component contains equally many plus and minus signs.
Thus, for a coordinate in $(a,b]$, a plus has $m-b$
rejected minus partners to its right, and a minus has $a$
rejected plus partners to its left.
Since the unrestricted drift is $G^{\rm free}x=-Nx$,
removing these exchanges adds $2(m-b)$ to the drift of a
plus and $-2a$ to that of a minus.
For $i\in I$, define $D_i(x)=m-b+a$, $b_i(x)=m-a-b,$ and $W_i(x)=D_i(x)x_i.$ We write $D_I$ and $b_I$ for the common values of $D_i$
and $b_i$ on $I$. The drift then takes the form
\begin{equation}\label{eq:input-drift}
 G_nx=-Nx+W(x)+b(x).
\end{equation}

Define the convex cone
\[
 \mathcal K=
 \left\{z\in\mathbb R^N:
 \sum_i z_i=0,\quad
 \sum_{i\le2j}z_i\ge0\ (1\le j<m)\right\},
\]
and let $\mathcal C$ be the convex cone of mean zero
decreasing vectors that are constant on each pair.
For $c\in\mathcal C$ and $z\in\mathcal K$,
summation by parts gives
\[
 c\cdot z
 =\sum_{j=1}^{m-1}(c_{2j}-c_{2j+1})
   \sum_{i\le2j}z_i
 \ge0.
\]
Moreover, $\mathcal C\subseteq\mathcal K$. Since $D(x)$ is nonnegative and constant on each component,
and each component has nonnegative even prefix sums and
total sum zero, we have $W(x)\in\mathcal K$.
The values of $b(x)$ decrease across components, and
\eqref{eq:input-drift} gives $\sum_i b_i(x)=0$, since
$\sum_i(G_nx)_i=\sum_i x_i=\sum_i W_i(x)=0$.
Consequently, we have $b(x)\in\mathcal C,$ $b(x)\cdot x=0,$ and $|b(x)|\le D(x).$

Let $ M_t=X_t-\sigma-\int_0^t G_nx(X_r)\,dr$ be the coordinate Dynkin martingale, and define
\begin{align*}
 \mathcal M_t
 &=\int_0^t e^{-N(t-r)}\,dM_r,&
 R_t
 &=\int_0^t e^{-N(t-r)}(W+b)(X_r)\,dr,\\
 A_t
 &=\int_0^t e^{-N(t-r)}b(X_r)\,dr,&
 J_t
 &=\int_0^t e^{-N(t-r)}D(X_r)\,dr.
\end{align*}
By variation of constants,
\begin{equation}\label{eq:foundation-decomposition}
 X_t=e^{-Nt}\sigma+\mathcal M_t+R_t.
\end{equation}
By the cone properties, we have $A_t\in\mathcal C,$ $R_t-A_t\in\mathcal K,$ and $R_t\in\mathcal K.$ With $P=I-\mathbf1\mathbf1^{\mathsf T}/N$,
the jump covariance of the unrestricted chain is
\begin{equation}\label{eq:q-free}
 Q^{\rm free}(x)
 =4\sum_{i<j:x_i\ne x_j}
 (e_i-e_j)(e_i-e_j)^{\mathsf T}
 =2NP+2xx^{\mathsf T}\preceq4NI.
\end{equation}
The jump covariance of the constrained chain is bounded
above by $Q^{\rm free}(x)$ in the positive semidefinite order. Integrating the conditional jump variances therefore gives $\E\mathcal M_t=0, $ and
\begin{equation}\label{eq:foundation-covariance}
 \operatorname{Cov}(\mathcal M_t)
 \preceq2(1-e^{-2Nt})I\preceq4v(t)I.
\end{equation}

\paragraph{The fluctuation estimates}

Write $Z_t^{\mathrm p}=X_t-e^{-Nt}\sigma$ and recall $S_I(z)$.
For an interval partition $\mathcal P$ of $\{1,\ldots,N\}$, with
blocks $I=(l_I,r_I]$, define
\begin{equation}\label{eq:preliminary-T-definition}
 \mathcal T_{\mathcal P}(z)=\sum_IS_I(\sigma\odot z)
                         [S_{[1,l_I]}(z)+S_{[1,r_I]}(z)],
\end{equation}
For the component partition $\mathcal P_t$ of
$X_t$, write $\delta_I=S_I(\sigma\odot Z_t^{\mathrm p})$ and
$\delta=\sigma\cdot Z_t^{\mathrm p}$.

\begin{lemma}\label{lem:preliminary-fluctuations}
Uniformly in the initial state $\sigma$ and time $t\ge0$,
\begin{equation}\label{eq:foundation-regulator-energy}
 \E\|A_t\|^2+\E\|J_t\|^2+\E\|R_t\|^2\le Cv(t)\log^3(N+2).
\end{equation}
\begin{equation}\label{eq:input-moments}
 \E\left[\delta^2+\sum_{I\in\mathcal P_t}\delta_I^2\right]
 +\E|\mathcal T_{\mathcal P_t}(Z_t^{\mathrm p})|
 \le CNv(t)\log^3(n+1).
\end{equation}
\end{lemma}

The proof is given in Appendix~\ref{sec:interval-bounds}.


\subsubsection{Entropy estimates}

\paragraph{Differentiating the entropy}

For $t>0$, $f_t=\mu_t/\nu_t$ and

\begin{equation}\label{eq:B-definition}
 B_t=\sum_x\sum_{y\sim x}\mu_t(x)
 \left[\frac{f_t(y)}{f_t(x)}-1-\log\frac{f_t(y)}{f_t(x)}\right]\ge0.
\end{equation}

The densities are strictly positive by irreducibility. Differentiating $H_0=D(\mu_t\Vert q_t)$, using the forward equation, and transferring $G_n$ by symmetry gives
\begin{equation}\label{eq:foundation-general-entropy}
 H_0'=-B_t+\E\left[\frac{G_nq_t(X_t)}{q_t(X_t)}
                                      -\partial_t\log q_t(X_t)\right].
\end{equation}

First calculate the term in brackets without rejections. Let
$c_t=e^{-Nt}/(1-e^{-2Nt})$. There are $(N+\sigma\cdot x)/4$ sites of each matching type $(\sigma_i,x_i)=(+,+),(-,-)$, and $(N-\sigma\cdot x)/4$ of each mismatching type.

An exchange between a \((+,+)\) site and a \((-,-)\) site multiplies $q_t$ by
$((1-e^{-Nt})/(1+e^{-Nt}))^2$, between two mismatching sites it multiplies $q_t$ by $((1+e^{-Nt})/(1-e^{-Nt}))^2$, and all other exchanges leave $q_t$ unchanged. Hence
\[
\begin{aligned}
 \frac{G^{\rm free}q_t}{q_t}
 ={}&\frac{(N+\sigma\cdot x)^2}{16}
 \left[\left(\frac{1-e^{-Nt}}{1+e^{-Nt}}\right)^2-1\right]+\frac{(N-\sigma\cdot x)^2}{16}
 \left[\left(\frac{1+e^{-Nt}}{1-e^{-Nt}}\right)^2-1\right],\\
 \partial_t\log q_t={}&-Nc_t(\sigma\cdot x-Ne^{-Nt}).
\end{aligned}
\]

Subtracting and simplifying gives
\begin{equation}\label{eq:foundation-free-residual}
 \frac{G^{\rm free}q_t}{q_t}-\partial_t\log q_t
 =c_t^2(\sigma\cdot x-Ne^{-Nt})^2.
\end{equation}


Let $z=x-e^{-Nt}\sigma$ and, for each component $I$, write
$s_I=S_I(\sigma)$ and $\delta_I=S_I(\sigma\odot z)$. For rejected exchanges from a plus in $I$ to a minus in $I'>I$,
the matching and mismatching pair counts are respectively
\[
\begin{aligned}
R_+&=\frac{[(1+e^{-Nt})|I|+s_I+\delta_I]
[(1+e^{-Nt})|I'|+\delta_{I'}-s_{I'}]}{16},\\
R_-&=\frac{[(1-e^{-Nt})|I|-s_I-\delta_I]
[(1-e^{-Nt})|I'|-\delta_{I'}+s_{I'}]}{16}.
\end{aligned}
\]

Their residual contribution simplifies to
\[
\begin{aligned}
&\left[\left(\frac{1-e^{-Nt}}{1+e^{-Nt}}\right)^2-1\right]R_+
+\left[\left(\frac{1+e^{-Nt}}{1-e^{-Nt}}\right)^2-1\right]R_-\\
&\qquad=c_t^2(s_I+\delta_I)(\delta_{I'}-s_{I'})
-\frac{c_t}{2}
\left[|I|(\delta_{I'}-s_{I'})
+|I'|(s_I+\delta_I)\right].
\end{aligned}
\]


The coefficients of $\delta_I$ and $s_I$ in the sum of
the linear terms are $D_I$ and $b_I$, respectively.
Since $\sum_I s_I=0$,
\[
\begin{aligned}
\sum_{I<I'}(s_I+\delta_I)(\delta_{I'}-s_{I'})
={}&\frac12\left(\delta^2-\sum_I\delta_I^2+\sum_I s_I^2\right)\\
&+\sum_I\delta_I
[S_{[1,l_I]}(\sigma)+S_{[1,r_I]}(\sigma)].
\end{aligned}
\]


At component endpoints the prefixes of $x$ vanish, so the last sum is $-e^{Nt}\mathcal T_{\mathcal P}(z)$. Subtracting the rejected moves from \eqref{eq:foundation-free-residual} therefore proves

\begin{align}
 H_0'={}&-B_t+c_t\E[D(X_t)\cdot(\sigma\odot Z_t^{\mathrm p})
                                    +\sigma\cdot b(X_t)]\notag\\
 &+\frac{c_t^2}{2}\E\left[\delta^2+\sum_I\delta_I^2-\sum_Is_I^2\right]
 +e^{Nt}c_t^2\E\mathcal T_{\mathcal P_t}(Z_t^{\mathrm p}).
 \label{eq:input-identity}
\end{align}

\paragraph{Two useful consequences}

The term involving $D$ in \eqref{eq:input-identity} need not have a sign. We handle it by writing it as a derivative plus a bounded error. Define
\[
 F_D(t)=\E[(\sigma\odot\mathcal M_t)\cdot J_t+3\|A_t\|^2],
\]
and $q_b(t)=\E[\mathcal M_t\cdot A_t].$ Then we have
\begin{equation}\label{eq:foundation-scalar-bounds}
 |F_D(t)|+|q_b(t)|\le Cv(t)\log^3(N+2).
\end{equation}

Using $d\mathcal M=-N\mathcal M\,dt+dM$, $dJ=(D-NJ)\,dt$, and $dA=(b-NA)\,dt$, the product rule gives
\begin{equation}
F_D'+2NF_D=\E[(\sigma\odot\mathcal M_t)\cdot D(X_t)
                                      +6A_t\cdot b(X_t)],
\label{eq:FD-evolution}
\end{equation}

\begin{equation}
\label{eq:qb}
q_b'+2Nq_b=\E[\mathcal M_t\cdot b(X_t)].
\end{equation}
The stochastic integrals have mean zero, and these identities establish absolute continuity.

Since $Z_t^{\mathrm p}=\mathcal M_t+R_t$, we will use
\begin{equation}\label{eq:input-FD}
 \E[D(X_t)\cdot(\sigma\odot Z_t^{\mathrm p})]
 \le F_D'(t)+2NF_D(t).
\end{equation}
The bounds in \eqref{eq:foundation-scalar-bounds} and \eqref{eq:input-FD} are proved at the end of
Appendix~\ref{sec:interval-bounds}.

Since $D(\mu_t\Vert\nu_t)=H_0+\log q_t(E_m)$, when $e^{-Nt}\le1/2$, \eqref{eq:input-identity}, \eqref{eq:input-FD}, and \eqref{eq:input-moments} give
\begin{equation}\label{eq:input-reduced}
\begin{aligned}
 \frac{d}{dt}D(\mu_t\Vert\nu_t)
 &\le-B_t+c_t\E[\sigma\cdot b(X_t)]+c_t(F_D'+2NF_D)\\
 &\quad+CNe^{-Nt}\log^3(n+1)+\frac{d}{dt}\log q_t(E_m).
\end{aligned}
\end{equation}

 Since $\sigma,R_t\in\mathcal K$ and $b(X_t)\in\mathcal C$, \eqref{eq:foundation-decomposition} gives
\[
 0\le e^{-Nt}\sigma\cdot b(X_t)
 =-\mathcal M_t\cdot b(X_t)-R_t\cdot b(X_t)
 \le-\mathcal M_t\cdot b(X_t).
\]

Thus, with $g_t=e^{Nt}c_t$,
\[
 0\le c_t\E[\sigma\cdot b(X_t)]\le-g_t(q_b'+2Nq_b).
\]

For either choice \(w(t)=c_t\) or \(w(t)=g_t\), direct differentiation gives $w(t)v(t)\le C,$ and
\[
0\le 2Nw(t)-w'(t)\le
\begin{cases}
C/(Nt^2),&t\le 1/N,\\
CN,&t\ge 1/N.
\end{cases}
\]
Let \(F\) be absolutely continuous and satisfy \(|F(t)|\le Cv(t)\log^3(N+2)\). Integration by parts gives
\begin{equation}
\label{eq:27}
\begin{aligned}
\left|\int_{N^{-2}}^T
w(t)\big(F'(t)+2NF(t)\big)\,dt\right|
&\le |w(T)F(T)|+|w(N^{-2})F(N^{-2})|\\
&\quad+\int_{N^{-2}}^T
(2Nw(t)-w'(t))|F(t)|\,dt\\
&\le C\log^3(N+2)\left(
1+\int_{N^{-2}}^{1/N}\frac{dt}{t}+NT
\right)
\le C\log^4(N+2).
\end{aligned}
\end{equation}
Here the endpoint terms are bounded using \(wv\le C\). For the integral, we use \(v(t)=Nt\) when \(t\le 1/N\) and \(v(t)=1\) when \(t\ge 1/N\). The final inequality follows from \(T\le C_0\log(N+2)/N\) and \(\log(N+2)\asymp\log N\).

We now apply \eqref{eq:27} to the two linear terms in \eqref{eq:input-identity}. Using \eqref{eq:input-FD} and \eqref{eq:qb} gives
\[
0\le c_t\mathbb E[\sigma\cdot b(X_t)]
\le -g_t(q_b'(t)+2Nq_b(t)).
\]
Thus \eqref{eq:27}, applied with \((w,F)=(c_t,F_D)\) and \((g_t,-q_b)\), respectively, shows that the time integrals of both linear terms in \eqref{eq:input-identity} are bounded above by \(C\log^4(N+2)\).

It remains to control the terms in \eqref{eq:input-identity} involving \(\delta\), \(\delta_I\), and \(T_{P_t}(Z_t^p)\). By \eqref{eq:input-moments}, their total positive contribution is at most
\[
CN \log^3(N+2)\int_{N^{-2}}^T
v(t)\left(c_t^2+e^{Nt}c_t^2\right)\,dt.
\]
Since
\[
c_t^2+e^{Nt}c_t^2
\le
\begin{cases}
C/(N^2t^2),&t\le 1/N,\\
Ce^{-Nt},&t\ge 1/N,
\end{cases}
\]
we obtain
\begin{equation}
\label{eq:foundation-weighted-derivative}
\begin{aligned}
&CN \log^3(N+2)\int_{N^{-2}}^T
v(t)\left(c_t^2+e^{Nt}c_t^2\right)\,dt\\
&\qquad\le C\log^3(N+2)\left[
\int_{N^{-2}}^{1/N}\frac{dt}{t}
+\int_{1/N}^{\infty}Ne^{-Nt}\,dt
\right]
\le C\log^4(N+2).
\end{aligned}
\end{equation}

%
%
%
%
%
%
%
%
%
%
%
%
%

%

Since $\sum_x\mu_{N^{-2}}(x)\log\mu_{N^{-2}}(x)\le0$,
\[
 H_0(N^{-2})\le N\log\frac2{1+e^{-1/N}}
 +\tfrac12\log\frac{1+e^{-1/N}}{1-e^{-1/N}}
 \le1+\tfrac12\log(4N).
\]

Integrating \eqref{eq:input-identity} over \([N^{-2},T]\), discarding the nonpositive terms \(-B_t\) and \(-\frac{c_t^2}{2}\mathbb E[\sum_{I\in P_t}s_I^2]\) gives

\begin{equation}\label{eq:input-entropy}
 \sup_{\sigma\in E_m}H_0(T)\le C\log^4(n+1),
 \qquad N^{-2}\le T\le C_0\log(n+1)/N.
\end{equation}

\subsection{Isotonic projections of the fluctuations}
\label{sec:comparison-energy}

Recall \eqref{eq:foundation-decomposition}, we need to measure certain deficits of the path $x$ relative to the
decaying initial shape $\alpha\sigma$. The appropriate test vectors are
those in $\mathcal C$: they decrease in pairs and have sum zero.
For $0\le\alpha\le1$, define
\[
 U_\alpha(x)=\frac12\|\operatorname{Proj}_{\mathcal C}(\alpha\sigma-x)\|^2,
\]
where $\operatorname{Proj}_{\mathcal C}(v)$ is the closest point of
$\mathcal C$ to $v$ in Euclidean distance. Equivalently,
\[
 U_\alpha(x)=\sup_{c\in\mathcal C}
       \{(\alpha\sigma-x)\cdot c-\tfrac12\|c\|^2\}.
\]
To see the equality, complete the square to identify the maximizer $p$.
The projection inequalities with $0$ and $2p$ give
$(\alpha\sigma-x)\cdot p=\|p\|^2$.
By summation by parts, the linear term in this supremum is a weighted sum of the differences between the corresponding prefix heights of \(\alpha\sigma\) and \(x\), with nonnegative weights. Adding a vector with
nonnegative even prefixes to $x$ can therefore only decrease $U_\alpha(x)$.


We next show that, along the Markov chain, the expected value of \(U_{e^{-Nt}}(X_t)\) admits a logarithmic bound, uniformly over the initial state.

\begin{theorem}\label{thm:dynamic-energy}
For every initial state $\sigma\in E_m$ and every $t\ge0$,
\begin{equation}\label{eq:dynamic-energy}
 \E_\sigma U_{e^{-Nt}}(X_t)
 \le C\bigl[1+\log(1+Ne^{-2Nt})\bigr].
\end{equation}
\end{theorem}

\subsubsection{Isotonic regression}
\label{subsec:energy-isotonic-facts}

\begin{figure}[H]
\centering
\begin{tikzpicture}[x=.88cm,y=.48cm,font=\small]
\begin{scope}
\node[anchor=south] at (3,5)
  {Partial sums and their concave majorant};
\draw[gray!55,->] (0,-.3)--(0,4.7);
\draw[gray!55,->] (0,0)--(6.35,0);
\foreach \k in {0,...,6} {
  \draw[gray!55] (\k,0)--(\k,-.12)
    node[below,black] {$\k$};
}
\draw[gray!60,line width=.8pt]
  (0,0)--(1,2)--(2,1)--(3,4)--(4,2)--(5,3)--(6,0);
\foreach \p in {(0,0),(1,2),(2,1),(3,4),(4,2),(5,3),(6,0)} {
  \fill[gray!75] \p circle (2pt);
}
\draw[blue!65!black,line width=1.3pt]
  (0,0)--(1,2)--(3,4)--(5,3)--(6,0);
\foreach \p in {(0,0),(1,2),(3,4),(5,3),(6,0)} {
  \fill[blue!65!black] \p circle (2.2pt);
}
\node[blue!65!black,above] at (2,3.15) {$\widehat S$};
\node[gray!75!black,below] at (3.85,1.85) {$S$};
\node[anchor=north,align=center] at (3,-1.1)
  {Slopes of $\widehat S$:
   $2,\ 1,\ 1,\ -\tfrac12,\ -\tfrac12,\ -3$.};
\end{scope}
\begin{scope}[xshift=8.1cm]
\node[anchor=south] at (3,5)
  {The original values and the decreasing fit};
\draw[gray!55,->] (0,-3.6)--(0,4.7);
\draw[gray!55,->] (0,0)--(6.35,0);
\foreach \h in {-3,0,3} {
  \draw[gray!55] (-.1,\h)--(0,\h)
    node[left,black] {$\h$};
}
\draw[blue!65!black,line width=1.3pt]
  (0,2)--(1,2)--(1,1)--(3,1)--(3,-.5)--(5,-.5)
  --(5,-3)--(6,-3);
\foreach \p in {(.5,2),(1.5,-1),(2.5,3),(3.5,-2),(4.5,1),(5.5,-3)} {
  \fill[black] \p circle (2.3pt);
}
\foreach \i in {1,...,6} {
  \node[below] at (\i-.5,-3.7) {$\i$};
}
\node[anchor=north] at (3,-4.6)
  {Dots: $z_i$; line: $(\Pi z)_i$.};
\end{scope}
\end{tikzpicture}
\caption{Decreasing least-squares fit of $z=(2,-1,3,-2,1,-3)$
via the least concave majorant of its partial sums.}
\label{fig:decreasing-fit}
\end{figure}
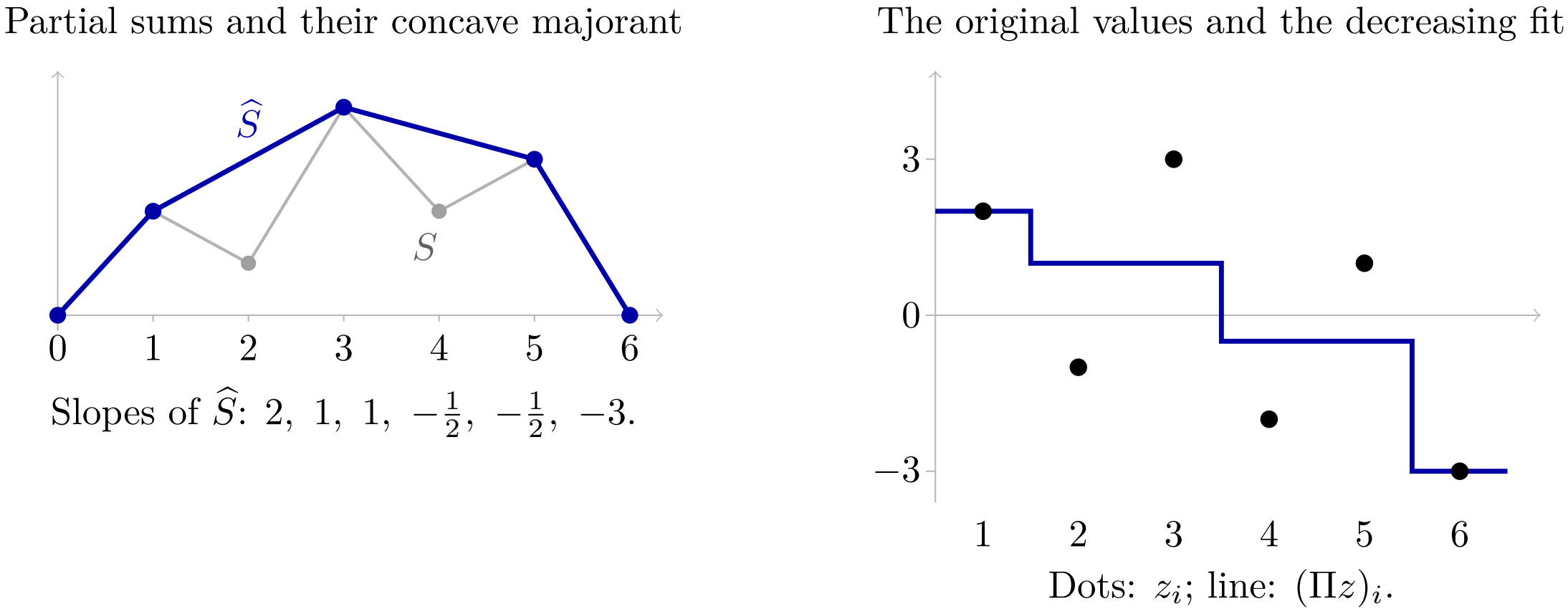

Given $z_1,\ldots,z_m$, write
$\mathcal M_m=\{r\in\mathbb R^m:r_1\ge\cdots\ge r_m\}$
and let
\[
 \Pi z=\underset{r\in\mathcal M_m}{\operatorname{argmin}}
                  \sum_{i=1}^m(z_i-r_i)^2.
\]
We use the classical graphical and min--max characterizations
of isotonic regression; see
\cite[Lemma~2.1 and (2.1)]{SoloffGuntuboyinaPitman2019},
with the coordinate order reversed. Set $S_0=0$, $S_k=\sum_{i\le k}z_i$, and let $\widehat S$
be the least concave majorant of the points $(k,S_k)$,
$0\le k\le m$.
Its successive slopes are the entries of $r=\Pi z$, so
\[
 \widehat S(k)=\sum_{i=1}^k r_i\ge S_k,
 \qquad 0\le k\le m.
\]
Equality holds at $k=0,m$ and at every $1\le k<m$ for which
$r_k>r_{k+1}$.
In particular, $\sum_{i=1}^m r_i=\sum_{i=1}^m z_i$.
Figure~\ref{fig:decreasing-fit} illustrates the construction.

On each maximal constant block $[a_0,b_0]$ of $r=\Pi z$,
\begin{equation}\label{eq:r-a0}
 r_{a_0}=\cdots=r_{b_0}
 =\frac{1}{b_0-a_0+1}\sum_{k=a_0}^{b_0}z_k.
\end{equation}
The min--max formula
\begin{equation}\label{eq:isotonic-minmax}
 (\Pi z)_i
 =\min_{1\le a\le i}\max_{i\le b\le m}
 \frac{\sum_{k=a}^b z_k}{b-a+1}
\end{equation}
implies that $\Pi$ preserve the order and that
$\Pi(z+c\mathbf{1})=\Pi z+c\mathbf{1}$ for $c\in\mathbb R$.
Consequently,
\begin{equation}\label{eq:isotonic-infinity-contraction}
 \|\Pi z-\Pi z'\|_\infty\le\|z-z'\|_\infty.
\end{equation}
For $A>0$, truncate $r$ to $[-A,A]$ by setting
$r_i^A=\max\{-A,\min\{r_i,A\}\}$.
%
Then
\begin{equation}\label{eq:inner-product-inequality}
 \operatorname{Proj}_{\mathcal M_m\cap[-A,A]^m}z=r^A.
\end{equation}
Indeed, $r^A\in\mathcal M_m\cap[-A,A]^m$, and
\eqref{eq:r-a0} gives $\langle z-r,r-r^A\rangle=0$.
For every $d\in\mathcal M_m\cap[-A,A]^m$,
\[
 \langle z-r^A,d-r^A\rangle
 =
 \langle z-r,d-r\rangle
 +
 \langle r-r^A,d-r^A\rangle
 \le0.
\]
The first term is nonpositive by the projection property of $r$,
and the second by coordinatewise clipping.

\subsubsection{Fitting a decreasing sequence to noise}

For $A>0$, define
\[
 W_A(z)=\sup_{d\in\mathcal M_m\cap[-A,A]^m}
                \{2z\cdot d-\|d\|^2\}.
\]
Completing the square shows that $W_A(z)$ is the reduction in squared
error obtained by fitting a decreasing sequence bounded by $A$, rather
than fitting the zero sequence. The next bound will be used for the
martingale fluctuations and for the independent noise added in
Section~\ref{sec:smooth}.

\begin{lemma}\label{lem:capped-isotonic}
Suppose $Z\in\mathbb R^m$ is centered and satisfies one of
the following conditions:
\begin{enumerate}
\item $\E\exp(s\sum_{i\in I}Z_i)\le\exp(vs^2|I|/2)$ for every
interval $I$ and every $s\in\mathbb R$; or
\item the coordinates of $Z$ are iid with variance at most $v$.
\end{enumerate}
Then,
\begin{equation}\label{eq:capped-isotonic-risk}
 \E W_A(Z)\le C_v\sum_{i=1}^m\min\{i^{-1},Ai^{-1/2}\}
             \le C_v[1+\log(1+mA^2)].
\end{equation}
\end{lemma}

\begin{proof}
For $S_k=\sum_{i\le k}Z_i$. We first establish
\begin{equation}\label{eq:isotonic-prefix-max}
 \left\|\max_{k\le\ell}|S_k|\right\|_2\le C\sqrt{v\ell},
 \qquad 1\le\ell\le m.
\end{equation}
Under condition (2), \eqref{eq:isotonic-prefix-max}
follows from Doob's $L^2$ maximal inequality and
$\E S_\ell^2\le v\ell$.
Under condition (1), $\E\left|\sum_{i\in I}Z_i\right|^4\le Cv^2|I|^2$ for every interval $I$. M\'oricz's maximal inequality
\cite[Theorem~1]{Moricz1976} implies \eqref{eq:isotonic-prefix-max}.

%
%
Grouping $k\ge i$ into dyadic ranges then gives $M_i^+=\max_{k\ge i}\frac{|S_k|}{k},$ and
\begin{equation}\label{eq:isotonic-average-max}
 \|M_i^+\|_2\le
 \sum_{r\ge0}\frac{C_v\sqrt{\min(2^{r+1}i,m)}}{2^ri}
 \le\frac{C_v}{\sqrt i}.
\end{equation}
The reversed sequence gives
$M_i^-=\max_{a\le i}|S_m-S_{a-1}|/(m-a+1)$ with
$\|M_i^-\|_2\le C_v/\sqrt{m-i+1}$.

Write $u^+=\max(u,0)$. Taking $a=1$ or $b=m$ in \eqref{eq:isotonic-minmax} shows that
$(\Pi Z)_i^+\le M_i^+$ and $(-\Pi Z)_i^+\le M_i^-$. The \eqref{eq:r-a0} and \eqref{eq:inner-product-inequality} give
\[
 W_A(Z)=2\sum_i\phi_A((\Pi Z)_i),\qquad
 \phi_A(u)=\begin{cases}u^2/2,&|u|\le A,\\
 A|u|-A^2/2,&|u|>A.
 \end{cases}
\]
Since $\phi_A(u)\le\min(u^2/2,A|u|)$, the \eqref{eq:isotonic-average-max} and $\|M_i^-\|_2\le C_v/\sqrt{m-i+1}$ prove
the first bound in \eqref{eq:capped-isotonic-risk}. Split the sum at
$i=A^{-2}$ for the second; when $mA^2\le1$, it is at most $2A\sqrt m$.
\end{proof}
Set
\[
 \Phi_A(v)=\sup_{c\in\mathcal C,\ \|c\|_\infty\le A}
              \{v\cdot c-\tfrac12\|c\|^2\}
\]
and $ q_i(v)=\tfrac12(v_{2i-1}+v_{2i})$. Every vector in $\mathcal C$ repeats a decreasing sequence twice. Therefore
\begin{equation}\label{eq:physical-pair-potential}
 \Phi_A(v)=\sup_{\substack{d\in\mathcal M_m,\ \sum_i d_i=0\\|d_i|\le A}}
             \{2q(v)\cdot d-\|d\|^2\}\le W_A(q(v)).
\end{equation}
For $Z$ with centered i.i.d.\ coordinates of bounded variance,
Lemma~\ref{lem:capped-isotonic} applied to $q(Z)$ gives
\begin{equation}\label{eq:capped-iid-risk}
 \E\Phi_A(Z)\le C[1+\log(1+NA^2)].
\end{equation}

\subsubsection{Back to the chain}

%

For $x\in E_m$, Abel summation shows
$-q(x)\cdot d\le0$ for every decreasing $d$, so $\Pi(-q(x))=0$.
Since $q(\alpha\sigma-x)$ has zero sum, the projection
$c_\alpha(x)=\operatorname{Proj}_{\mathcal C}(\alpha\sigma-x)$
repeats its decreasing fit twice. By \eqref{eq:isotonic-infinity-contraction}, $\|c_\alpha(x)\|_\infty\le\alpha,$ and $U_\alpha(x)=\Phi_\alpha(\alpha\sigma-x).$ 

Now $R_t\cdot c\ge0$ for every $c\in\mathcal C$. Subtracting $R_t$
can therefore only decrease the objective defining $\Phi_\alpha$. Applied to
\eqref{eq:foundation-decomposition}, we obtain
\begin{equation}\label{eq:energy-martingale-reduction}
 U_{e^{-Nt}}(X_t)=\Phi_{e^{-Nt}}(-\mathcal M_t-R_t)
                  \le\Phi_{e^{-Nt}}(-\mathcal M_t).
\end{equation}

We claim that, for every set $I$ of physical sites and every real $a$,
\begin{equation}\label{eq:martingale-interval-concentration}
 \E_\sigma\exp\left(a\sum_{i\in I}\mathcal M_{t,i}\right)
 \le\exp(Ca^2|I|).
\end{equation}
Firstly, $|W_i+b_i|\le N$ gives
\[
 |R_{t,i}|\le\int_0^t Ne^{-N(t-r)}\,dr=1-e^{-Nt},
 \qquad |\mathcal M_{t,i}|\le1+e^{-Nt}+|R_{t,i}|\le2.
\]
Thus \eqref{eq:martingale-interval-concentration} is immediate for $|a|>1$.
For $|a|\le1$, fix $t$ and define the scalar martingale
$\widetilde M_s=\int_0^s e^{-N(t-r)}\sum_{i\in I}dM_{r,i}$, where $M$ is the
Dynkin martingale of $X$. Only exchanges between $I$ and $I^c$ contribute to the jumps
of $\widetilde M_s$, with
$|\Delta\widetilde M_s|\le 2e^{-N(t-s)}$
and total jump rate at most $N|I|$. Applying the jump formula to $e^{a\widetilde M_s}$, and using
$\E_\sigma\int_0^s ae^{a\widetilde M_{r-}}\,d\widetilde M_r=0$, we obtain

\[
\begin{aligned}
\E_\sigma e^{a\widetilde{M}_s}
&=1+\E_\sigma\int_0^s ae^{a\widetilde{M}_{r-}}\,d\widetilde{M}_r\\
&\quad+\int_0^s
\E_\sigma\left[
e^{a\widetilde{M}_{r-}}
\sum_{e\text{ crossing }I}
\bigl(e^{a\Delta_e\widetilde{M}_r}-1-a\Delta_e\widetilde{M}_r\bigr)
\right]dr\\
&\le 1+\frac{e^2a^2}{2}
\int_0^s \E_\sigma e^{a\widetilde{M}_{r-}}
\,4e^{-2N(t-r)}N|I|\,dr\\
&=1+2e^2a^2N|I|
\int_0^s e^{-2N(t-r)}
\E_\sigma e^{a\widetilde{M}_r}\,dr.
\end{aligned}
\]

Gronwall's inequality~\cite{teschl2012} gives
$\E_\sigma e^{a\widetilde{M}_t}\le e^{e^2a^2|I|}$,
proving \eqref{eq:martingale-interval-concentration}.


\begin{proof}[Proof of Theorem~\ref{thm:dynamic-energy}]
By~\eqref{eq:martingale-interval-concentration},
$-q(\mathcal M_t)$ satisfies the first hypothesis in Lemma~\ref{lem:capped-isotonic}.
Combine with
\eqref{eq:energy-martingale-reduction} and
\eqref{eq:physical-pair-potential}, we obtain
\[
 \E_\sigma U_{e^{-Nt}}(X_t)
 \le\E_\sigma\Phi_{e^{-Nt}}(-\mathcal M_t)
 \le\E_\sigma W_{e^{-Nt}}(-q(\mathcal M_t))
 \le C[1+\log(1+me^{-2Nt})].
\]
\end{proof}

\subsection{Bounded isotonic regression at returns to zero}\label{sec:coverage}
We work in paired coordinates. For $v\in\mathbb R^m$,
write $H_j(v)=\sum_{i\le j}v_i$ and let $\mathcal C_{m,K}=\mathcal C_m\cap[-K,K]^m,$ where $\mathcal C_m=\{v\in\mathcal M_m:H_m(v)=0\}.$ Write
$\operatorname{clip}_K(r)=\max(-K,\min(r,K))$ for the
nearest point to $r$ in this interval.

\begin{lemma}\label{lem:coverage-projection-facts}
Let $v=\Proj_{\mathcal M_m}z$ be the closest decreasing vector to $z$.
To project onto $\mathcal C_{m,K}$, subtract a common constant from its entries
and cut them to $[-K,K]$:
\begin{equation}\label{eq:coverage-waterfill}
 \Proj_{\mathcal C_{m,K}}z
   =\operatorname{clip}_K(v-\lambda\mathbf1),
\end{equation}
where $\lambda$ is any solution of
$\sum_i\operatorname{clip}_K(v_i-\lambda)=0$.
\end{lemma}

\begin{proof}
A suitable $\lambda$ exists by continuity, since
$\sum_{i=1}^m\operatorname{clip}_K(v_i-\lambda)$ has
limits $mK$ and $-mK$ as $\lambda$ tends to $-\infty$
and $+\infty$.

By \eqref{eq:isotonic-minmax} and
\eqref{eq:inner-product-inequality},
$\operatorname{clip}_K(v-\lambda\mathbf1)$ is the
projection of $z-\lambda\mathbf1$ onto the set of
decreasing vectors in $[-K,K]^m$. Thus, for every
$y\in\mathcal C_{m,K}$,
\[
\begin{aligned}
&\bigl(z-\operatorname{clip}_K(v-\lambda\mathbf1)\bigr)
 \cdot\bigl(y-\operatorname{clip}_K(v-\lambda\mathbf1)\bigr)=\bigl(z-\lambda\mathbf1-\operatorname{clip}_K(v-\lambda\mathbf1)\bigr)
 \cdot\bigl(y-\operatorname{clip}_K(v-\lambda\mathbf1)\bigr)
\le0,
\end{aligned}
\]
since both $y$ and $\operatorname{clip}_K(v-\lambda\mathbf1)$
have zero sum. This is the projection condition, proving the claim.
\end{proof}


\begin{theorem}\label{thm:coverage}
Suppose $s,x\in[-1,1]^m$ satisfy $H_m(s)=H_m(x)=0,$ and $H_j(s),H_j(x)\ge0\quad(1\le j<m).$ Let $\alpha>0$, $K\ge\alpha$, and
$Z_i=(L_{2i-1}+L_{2i})/2$, where the $L_i$ are independent variables
with density $e^{-|z|}/2$. Set $g=\Proj_{\mathcal C_{m,K}}(\alpha s-x+Z)$.
There is an absolute $\gamma>0$ such that, for every $1\le j<m$ with
$H_j(x)=0$,
\begin{equation}\label{eq:coverage-paired}
 \mathbb E H_j(g)\ge\gamma\alpha H_j(s).
\end{equation}
\end{theorem}

\begin{proof}
Fix $j$ with $H_j(x)=0$, so that
$H_j(\alpha s-x)=\alpha H_j(s)$. Since $|s_i|\le1$, $H_m(s)=0$ and the prefix sums of
$x$ and $s$ are nonnegative, we have
\begin{equation}\label{eq:coverage-deterministic-envelope}
 H_r(\alpha s-x)\le\alpha\min(r,m-r),
 \qquad
 0\le\alpha H_j(s)\le\alpha\min(j,m-j).
\end{equation}

Write $S_r=H_r(Z)$ and $P_r=H_r(\alpha s-x)+S_r$.
Since $g\in\mathcal C_m$, we have $H_j(g)\ge0$.
It therefore suffices to show that
\[
 \mathbb P(H_j(g)\ge c\alpha H_j(s))\ge c
\]
for some absolute constant $c>0$.

By lemma~\ref{lem:coverage-projection-facts},
$g=\operatorname{clip}_K(v-\lambda\mathbf1)$, where
$v=\Proj_{\mathcal M_m}(\alpha s-x+Z)$. Let $A$ be the number of initial entries
of $g$ equal to $K$, and $B$ the number of final entries equal to $-K$.
Recall that $H_r(v)\ge H_r(\alpha s-x+Z)$, with equality at the endpoints of the maximal constant blocks
of \(v\). In particular, $H_A(v)=P_A$ and $H_{m-B}(v)=P_{m-B}$.

Suppose $A<j<m-B$, and set $q=(j-A)/(m-A-B)$.
On this interval, passing from $v$ to $g$ subtracts $\lambda$ from every
entry. Since $g_i=v_i-\lambda$ for $A<i\le m-B$, the partial sums
$H_r(g)-H_A(g)$ differ from $H_r(v)-H_A(v)$ by
$-\lambda(r-A)$ on $A\le r\le m-B$. This difference is
linear in $r$, so subtracting the linear interpolant between
the endpoint values at $A$ and $m-B$ gives the same result
for the partial sums of $g$ and $v$. Since $H_A(g)=KA$ and $H_{m-B}(g)=KB$, by $H_j(v)\ge P_j$ and
\eqref{eq:coverage-deterministic-envelope}
\begin{align}
 H_j(g)
 &=K[(1-q)A+qB]+H_j(v)-(1-q)P_A-qP_{m-B}\notag\\
 &\ge \alpha H_j(s)+T_{A,B}+(K-\alpha)[(1-q)A+qB].
 \label{eq:coverage-trim}
\end{align}
Here, for $0\le a<j<m-b$, $q_{a,b}=\frac{j-a}{m-a-b},$ and 
\[
 T_{a,b}=S_j-(1-q_{a,b})S_a-q_{a,b}S_{m-b}.
\]
Thus $T_{a,b}$ is the height of the noise path at $j$ above the chord
joining $(a,S_a)$ to $(m-b,S_{m-b})$. See Figure~\ref{fig:noise-chords}.

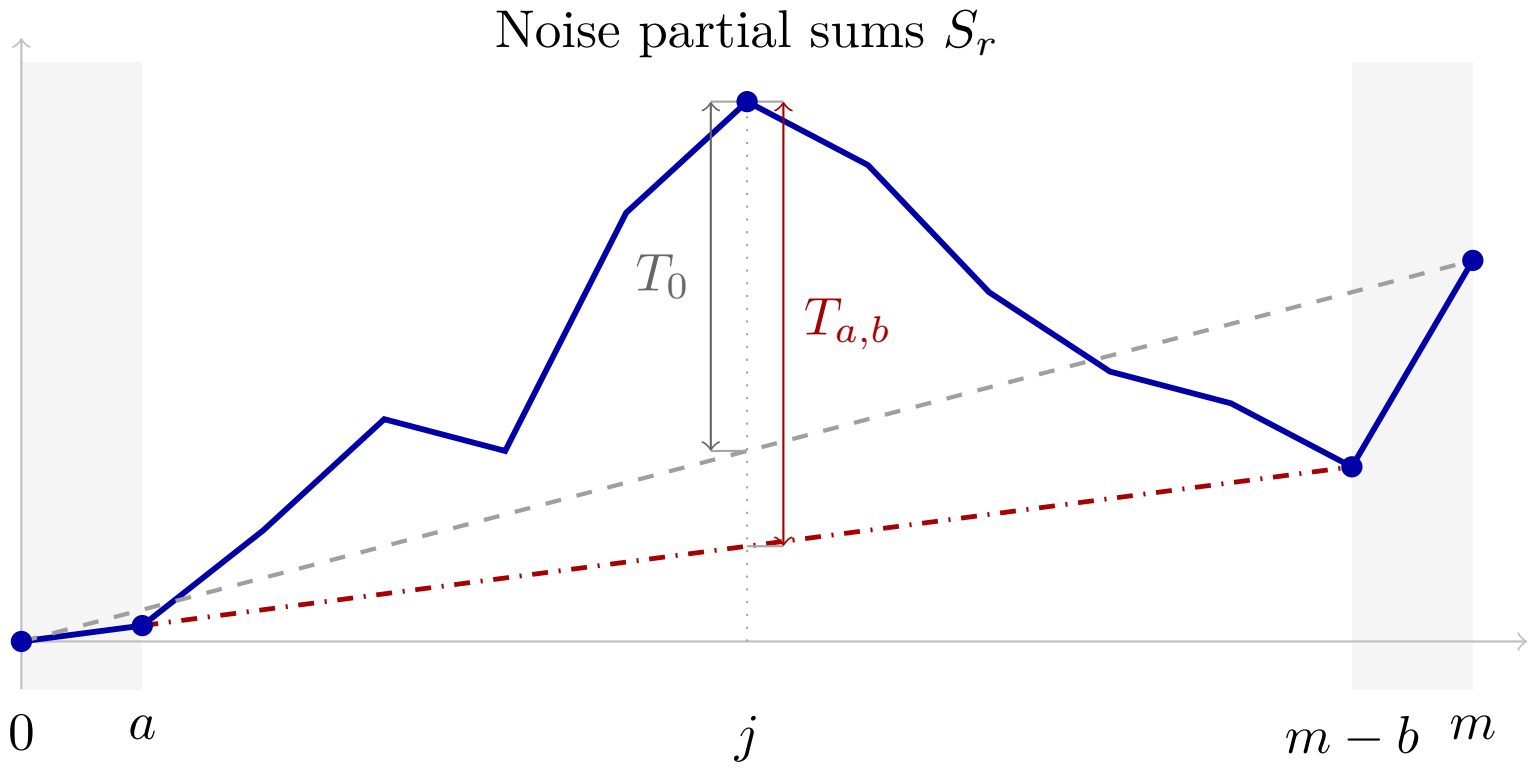
\begin{figure}[H]
\centering
\begin{tikzpicture}[x=.8cm,y=1.05cm,font=\small]
\fill[gray!8] (0,-.3) rectangle (1,3.65);
\fill[gray!8] (11,-.3) rectangle (12,3.65);
\draw[gray!50,->] (0,-.3)--(0,3.8);
\draw[gray!50,->] (0,0)--(12.45,0);
\draw[blue!65!black,line width=1.1pt] (0,0)--(1,.1)--(2,.7)--(3,1.4)--(4,1.2)--(5,2.7)--(6,3.4)--(7,3)--(8,2.2)--(9,1.7)--(10,1.5)--(11,1.1)--(12,2.4);
\draw[gray!75,dashed,line width=.8pt] (0,0)--(12,2.4);
\draw[red!65!black,dash dot,line width=.9pt] (1,.1)--(11,1.1);
\draw[gray!70,dotted] (6,0)--(6,3.4);
\draw[<->,gray!80!black] (5.7,1.2)--(5.7,3.4) node[midway,left] {$T_0$};
\draw[<->,red!65!black] (6.3,.6)--(6.3,3.4) node[midway,right] {$T_{a,b}$};
\draw[gray!70] (5.7,3.4)--(6.3,3.4) (5.7,1.2)--(6,1.2) (6,.6)--(6.3,.6);
\foreach \p in {(0,0),(1,.1),(6,3.4),(11,1.1),(12,2.4)} {\fill[blue!65!black] \p circle (2pt);}
\node[above] at (6,3.55) {Noise partial sums $S_r$};
\node[below] at (0,-.34) {$0$};
\node[below] at (1,-.34) {$a$};
\node[below] at (6,-.34) {$j$};
\node[below] at (11,-.34) {$m-b$};
\node[below] at (12,-.34) {$m$};
\end{tikzpicture}
\caption{The $T_{a,b}$ and $T_0$ are the signed
vertical distances from $(j,S_j)$ to the chords joining
$(a,S_a)$ to $(m-b,S_{m-b})$ and $(0,0)$ to $(m,S_m)$,
respectively.}
\label{fig:noise-chords}
\end{figure}

If $j\le A$ or $j\ge m-B$, then $H_j(g)=Kj$ or
$H_j(g)=K(m-j)$, respectively, so
$H_j(g)\ge K\min(j,m-j)$.
Otherwise, by concavity of $r\mapsto H_r(g)$ and $H_A(g)=KA$ and $H_{m-B}(g)=KB$,
\[
 H_j(g)\ge\frac{KA(m-j)}{m-A},
 \qquad
 H_j(g)\ge\frac{KBj}{m-B}.
\]
Thus, if $H_j(g)<\varepsilon K\min(j,m-j)$ for
$0<\varepsilon<1/2$, then
\begin{equation}\label{eq:coverage-short-caps}
\begin{aligned}
 A&<\frac{\varepsilon m\min(j,m-j)}{m-j}
 \le2\varepsilon j,\\
 B&<\frac{\varepsilon m\min(j,m-j)}{j}
 \le2\varepsilon(m-j).
\end{aligned}
\end{equation}

Now let $T_0=T_{0,0}=S_j-\frac{j}{m}S_m$ and
$V=\frac{j(m-j)}{m}$.
%
%
The $Z_i$ are independent and symmetric, with variance $1$ and fourth
moment $9/2$. Hence $\mathbb ET_0^2=V$ and
$\mathbb ET_0^4\le6V^2$. Applying Paley--Zygmund to $T_0^2$ and then
using symmetry gives
\begin{equation}
\label{eq:prob-T0}
\mathbb{P}\left(T_0\ge\sqrt{V/2}\right)\ge\frac{1}{48}.
\end{equation}

Fix $0<\eta\le1/4$, and consider integers $0\le a\le\eta j$, $0\le b\le\eta(m-j)$. We use a maximum because $A$ and $B$
are themselves determined by the noise. The identity
\[
 T_{a,b}-T_0
  =\left(\frac{j}{m}-q_{a,b}\right)S_m-(1-q_{a,b})S_a
          +q_{a,b}(S_m-S_{m-b})
\]
and the bounds
\[
 |\frac{j}{m}-q_{a,b}|=\frac{|a(m-j)-jb|}{m(m-a-b)}\le C\eta \frac{j(m-j)}{m^2},\qquad
 1-q_{a,b}\le C\frac{m-j}{m},\qquad q_{a,b}\le C\frac{j}{m}
\]
give, by Doob's $L^2$ inequality,
\[
 \|\max_{a,b}|T_{a,b}-T_0|\|_2
 \le C\left[\eta \frac{j(m-j)}{m^{3/2}}
       +\frac{m-j}{m}\sqrt{\eta j}+\frac{j}{m}\sqrt{\eta(m-j)}\right]
 \le C\sqrt{\eta V}.
\]
Choose an absolute $\eta>0$ sufficiently small. Markov's inequality gives
$$\mathbb P(\max_{a,b}|T_{a,b}-T_0|>\sqrt V/(2\sqrt2))\le C\eta\le1/96.$$
Together with the \eqref{eq:prob-T0}, we can show that, with
probability at least $1/96$, simultaneously for all these integer $a,b$, $T_{a,b}>0.$

Take $\varepsilon=\eta/2$. On the event of $T_{a,b}>0, 
\text{for all }0\le a\le\eta j,\quad
0\le b\le\eta(m-j)$, either
$H_j(g)\ge\varepsilon K\min(j,m-j)\ge\varepsilon\alpha H_j(s)$, or
\eqref{eq:coverage-short-caps} puts $(A,B)$ among the pairs just considered.
In the latter case \eqref{eq:coverage-trim}, $K\ge\alpha$ give
$H_j(g)\ge\alpha H_j(s)$. Thus $H_j(g)\ge\varepsilon\alpha H_j(s)$ throughout
an event of probability at least $1/96$. Since $r\mapsto H_r(g)$ is concave with zero
endpoint values, $H_j(g)\ge0$ always. 
\end{proof}

\begin{corollary}\label{cor:coverage-conormal}
Let $\sigma,x\in E_m$, and let $b\in\mathcal C$ satisfy $b\cdot x=0$.
For independent standard Laplace physical coordinates $L_i$, let
\[
 g_\alpha(x)=\mathbb E\Proj_{\mathcal C\cap[-\alpha,\alpha]^N}
                         (\alpha\sigma-x+L).
\]
Then for every $\alpha>0$,
\begin{equation}\label{eq:coverage-conormal}
 g_\alpha(x)\cdot b\ge\gamma\alpha\,\sigma\cdot b.
\end{equation}
\end{corollary}

\begin{proof}
Since vectors in $\mathcal C$ are constant on each pair,
the projection onto $\mathcal C\cap[-\alpha,\alpha]^N$
reduces to projection of the pair averages onto
$\mathcal C_{m,\alpha}$.
Write $s=q(\sigma)$, $\xi=q(x)$, and
$b_i'=b_{2i-1}=b_{2i}$. Let
\[
 g=\Proj_{\mathcal C_{m,\alpha}}(\alpha s-\xi+q(L)).
\]
Summation by parts gives
\[
 0=b\cdot x=2\sum_{j<m}(b_j'-b_{j+1}')H_j(\xi).
\]
Since $b'$ is decreasing and $H_j(\xi)\ge0$,
\[
 b_j'>b_{j+1}'\implies H_j(\xi)=0.
\]
Applying Theorem~\ref{thm:coverage} with $K=\alpha$ gives
\[
\begin{aligned}
 g_\alpha(x)\cdot b
 &=2\sum_{j<m}(b_j'-b_{j+1}')\E H_j(g)\\
 &\ge2\gamma\alpha\sum_{j<m}(b_j'-b_{j+1}')H_j(s)\\
 &=\gamma\alpha\,\sigma\cdot b.
\end{aligned}
\]
\end{proof}

\subsection{Bounding the boundary contribution}
\label{sec:smooth}

In this section, we will bound $c_t\E_{\mu_t}[\sigma\cdot b]$ in \eqref{eq:input-reduced} by a small fraction
of $B_t$, plus the logarithmic error from
Section~\ref{sec:comparison-energy} and an exponentially decaying error.

\begin{proposition}\label{prop:smooth-absorption}
For every $\varepsilon>0$ there is $C_\varepsilon<\infty$ such that,
whenever $e^{-Nt}\le1/2$,
\begin{equation}\label{eq:smooth-absorption}
\begin{aligned}
 \frac{e^{-Nt}}{1-e^{-2Nt}}\E_{\mu_t}[\sigma\cdot b]
 &\le\varepsilon B_t+C_\varepsilon N[1+\log(1+Ne^{-2Nt})]\\
 &\quad+CNe^{-Nt}\log^2(n+1).
\end{aligned}
\end{equation}
\end{proposition}

Fix $t>0$ and set $\theta=\operatorname{arctanh}e^{-Nt}$.
Since $q_t(x)\propto e^{\theta\sigma\cdot x}$, we have $\nu_t=\nu_\theta$. 

\subsubsection{Connect a test function to
entropy}

We shall apply \eqref{eq:reversible-cauchy-schwarz} to the heat-bath
generator $L_\theta$ from Section~\ref{sec:wmlsi}.
By \eqref{eq:wmlsi-production-comparison}, its entropy dissipation is at
most $(1+d)B_t$, where $d=\tanh(2\theta)=\frac{2e^{-Nt}}{1+e^{-2Nt}}.$
Thus a test function with $\E_{\mu_t}\Gamma_{L_\theta}(V)\le CN[1+\log(1+Ne^{-2Nt})]$
satisfies $|\E_{\mu_t} L_\theta V|\le C\sqrt{B_tN[1+\log(1+Ne^{-2Nt})]}$.
Our task is to choose $V$ whose drift also detects $\sigma\cdot b$.

\subsubsection{A smooth test function}


Completing the square in the definition of $\Phi_A$ gives
\begin{equation}\label{eq:PhiA-def}
 \Phi_A(v)=v\cdot p_A(v)-\frac12\|p_A(v)\|^2,
\end{equation}
where $p_A(v)=\operatorname{Proj}_{C\cap[-A,A]^N}(v)$. Thus $\nabla\Phi_A=p_A$. Since $\Phi_A$ is convex and
$p_A$ is $1$-Lipschitz, $H_A=\nabla^2\Phi_A$ exists almost everywhere
and satisfies $0\preceq H_A\preceq I$. For all $y\in\mathcal C\cap[-A,A]^N,$ the characterization of Euclidean projection gives
\[
 (v-p_A(v))\cdot(y-p_A(v))\le0.
\]
Taking $y=0$ and using~\eqref{eq:PhiA-def}, we obtain
\begin{equation}\label{eq:smooth-radial}
 \|p_A(v)\|^2\le2\Phi_A(v).
\end{equation}

Let $Z$ have independent standard Laplace coordinates, with density
$k(z)=2^{-N}e^{-\|z\|_1}$, and take $A=e^{-Nt}$ and $V_{e^{-Nt}}(x)=\E_Z\Phi_A(e^{-Nt}\sigma-x+Z).$ 
Differentiating under the integral gives
$\nabla V_{e^{-Nt}}=-g_{e^{-Nt}}$ and
\begin{equation}\label{eq:hessian-integral}
 \nabla^2V_{e^{-Nt}}(x)
 =\int H_A(e^{-Nt}\sigma-x+z)k(z)\,dz.
\end{equation}
By~\eqref{eq:hessian-integral} and $0\preceq H_A\preceq I$,
\[
 \|\nabla^2V_{e^{-Nt}}(x+h)
   -\nabla^2V_{e^{-Nt}}(x)\|_{\mathrm{op}}
 \le\|k(\cdot+h)-k\|_1\longrightarrow0
 \qquad\text{as }h\to0.
\]
Thus $V_{e^{-Nt}}$ is convex and $C^2$, and
$g_{e^{-Nt}}(x)\in C\cap[-A,A]^N$.

\begin{lemma}\label{lem:smooth-trace}
For every $x\in E_m$,
\begin{align*}
&V_{e^{-Nt}}(x) \le 2U_{e^{-Nt}}(x)+C[1+\log(1+Ne^{-2Nt})],\\
&\|g_{e^{-Nt}}(x)\|^2 \le 2V_{e^{-Nt}}(x),\\
&0 \le \operatorname{tr}\nabla^2V_{e^{-Nt}}(x)
   \le 2U_{e^{-Nt}}(x)+C[1+\log(1+Ne^{-2Nt})].
\end{align*}

\end{lemma}

\begin{proof}
Splitting the quadratic term in the definition of $\Phi_A$
and rescaling gives
\[
\begin{aligned}
\Phi_A(u+z)
&=\sup_{\substack{c\in\mathcal C\\\|c\|_\infty\le A}}
\left\{
\left(u\cdot c-\frac14\|c\|^2\right)
+\left(z\cdot c-\frac14\|c\|^2\right)
\right\}\\
&\le
\sup_{\substack{c\in\mathcal C\\\|c\|_\infty\le A}}
\left\{u\cdot c-\frac14\|c\|^2\right\}
+
\sup_{\substack{c\in\mathcal C\\\|c\|_\infty\le A}}
\left\{z\cdot c-\frac14\|c\|^2\right\}\\
&=2\Phi_{A/2}(u)+2\Phi_{A/2}(z).
\end{aligned}
\]
Taking $u=e^{-Nt}\sigma-x$ and using $\Phi_{A/2}(u)\le U_{e^{-Nt}}(x)$ and
$\E_Z\Phi_{A/2}(Z)\le C[1+\log(1+Ne^{-2Nt})]$, we obtain
\[
\begin{aligned}
 V_{e^{-Nt}}(x)
 &\le2\Phi_{A/2}(u)+2\E_Z\Phi_{A/2}(Z)\\
 &\le2U_{e^{-Nt}}(x)+C[1+\log(1+Ne^{-2Nt})].
\end{aligned}
\]

By Jensen's inequality and \eqref{eq:smooth-radial},
\[
\begin{aligned}
 \|g_{e^{-Nt}}(x)\|^2
 &=\left\|\E_Zp_A(u+Z)\right\|^2\le\E_Z\|p_A(u+Z)\|^2\\
 &\le2\E_Z\Phi_A(u+Z)=2V_{e^{-Nt}}(x).
\end{aligned}
\]

Integration by parts against the Laplace density yields
\[
\begin{aligned}
 \operatorname{tr}\nabla^2V_{e^{-Nt}}(x)
 &=\E_Z[\operatorname{sign}(Z)\cdot p_A(u+Z)]\\
 &\le\tfrac12\E_Z\|p_A(u+Z)\|^2+\E_Z\Phi_A(\operatorname{sign}Z)\\
 &\le V_{e^{-Nt}}(x)+C[1+\log(1+Ne^{-2Nt})].
\end{aligned}
\]
The middle inequality tests $\Phi_A(\operatorname{sign}Z)$ at $p_A(u+Z)$. The integration by parts is valid
coordinatewise because $p_A$ is Lipschitz and bounded and
$\partial_i k=-\operatorname{sign}(z_i)k$ is integrable. Positivity of
the Hessian gives the lower bound.
\end{proof}

\subsubsection{The error in a linear approximation}

For a differentiable function, the linear prediction for a jump
$x\to y$ is $\nabla V_{e^{-Nt}}(x)\cdot(y-x)=-g_{e^{-Nt}}(x)\cdot(y-x)$. Since the chain
makes finite jumps, we must also control the Taylor remainders in this prediction.
Summing these Taylor remainders with their jump rates gives
\[
 R_{V_{e^{-Nt}}}(x)=\sum_{y\sim x}L_\theta(x,y)
       [V_{e^{-Nt}}(y)-V_{e^{-Nt}}(x)+g_{e^{-Nt}}(x)\cdot(y-x)].
\]
Convexity gives $R_{V_{e^{-Nt}}}\ge0$, and $L_\theta V_{e^{-Nt}}=-g_{e^{-Nt}}\cdot L_\theta x+R_{V_{e^{-Nt}}}.$ Then we bound both this error and the rate of 
$\Gamma_{L_\theta}(V_{e^{-Nt}})$. The heat-bath rates lie in $[1-d,1+d]$.

\begin{lemma}\label{lem:smooth-remainder}
Suppose $0<e^{-Nt}\le1/2$. For every $x\in E_m$, we have
$0\le R_{V_{e^{-Nt}}}(x)\le CN[U_{e^{-Nt}}(x)+1+\log(1+Ne^{-2Nt})]$.
Under the law $\mu_t$ of the original chain,
$\E_{\mu_t}V_{e^{-Nt}}
+\E_{\mu_t}\|g_{e^{-Nt}}\|^2\le C[1+\log(1+Ne^{-2Nt})]$, and
\begin{align}
 \E_{\mu_t}R_{V_{e^{-Nt}}}
 &\le CN[1+\log(1+Ne^{-2Nt})],
 \label{eq:smooth-expected-bounds}\\
 \E_{\mu_t}\Gamma_{L_\theta}(V_{e^{-Nt}})
 &\le CN[1+\log(1+Ne^{-2Nt})].
 \label{eq:smooth-gamma}
\end{align}
\end{lemma}

\begin{proof}
Here is the reason for choosing Laplace noise. A jump $v=y-x$ changes
two coordinates by magnitude $2$, so $\|v\|_1=4$. Translating the noise
by any fraction of this jump changes its density by at most a constant:
$k(z+sv)\le e^4k(z)$ for $0\le s\le1$. \eqref{eq:hessian-integral} and $H_A\succeq0$ therefore imply
$\nabla^2V_{e^{-Nt}}(x+sv)\preceq e^4\nabla^2V_{e^{-Nt}}(x)$. Taylor's formula gives
\begin{equation}
\begin{aligned}
0&\le V_{e^{-Nt}}(x+v)-V_{e^{-Nt}}(x)+g_{e^{-Nt}}(x)\cdot v\\
 &\le\tfrac12e^4v^{\mathsf T}\nabla^2V_{e^{-Nt}}(x)v.
\end{aligned}
\label{eq:taylor-bound}
\end{equation}
The free jump covariance is $Q_{\rm free}=2NP+2xx^{\mathsf T}\preceq4NI$
by \eqref{eq:foundation-covariance} and \eqref{eq:q-free}.
Since $(y-x)(y-x)^{\mathsf T}\succeq0$ and
$L_\theta(x,y)\le1+d$,
\[
\begin{aligned}
 &\sum_{y\sim x}L_\theta(x,y)(y-x)(y-x)^{\mathsf T}\preceq
 (1+d)\sum_{y\sim x}(y-x)(y-x)^{\mathsf T}\preceq(1+d)Q_{\rm free}(x)
 \preceq4(1+d)NI.
\end{aligned}
\]
Summing the \eqref{eq:taylor-bound} and using
$\nabla^2V_{e^{-Nt}}(x)\succeq0$ gives
\[
\begin{aligned}
 R_{V_{e^{-Nt}}}(x)
 &\le\frac{e^4}{2}\sum_{y\sim x}L_\theta(x,y)
 (y-x)^{\mathsf T}\nabla^2V_{e^{-Nt}}(x)(y-x)\\
 &=\frac{e^4}{2}\operatorname{tr}\!\left[
 \nabla^2V_{e^{-Nt}}(x)
 \sum_{y\sim x}L_\theta(x,y)(y-x)(y-x)^{\mathsf T}
 \right]\\
 &\le2e^4(1+d)N\operatorname{tr}\nabla^2V_{e^{-Nt}}(x).
\end{aligned}
\]

Hence, by Lemma~\ref{lem:smooth-trace}.
Taking expectations in $R_{V_{e^{-Nt}}}(x)$ and in Lemma~\ref{lem:smooth-trace},
and applying Theorem~\ref{thm:dynamic-energy}, gives the upper bounds on
$\E_{\mu_t}V_{e^{-Nt}}$, $\E_{\mu_t}\|g_{e^{-Nt}}\|^2$, and
$\E_{\mu_t}R_{V_{e^{-Nt}}}$.

For a jump let $r_{xy}=V_{e^{-Nt}}(y)-V_{e^{-Nt}}(x)+g_{e^{-Nt}}(x)\cdot v$. Since
$\|\nabla V_{e^{-Nt}}\|_\infty\le A$ everywhere, $|V_{e^{-Nt}}(y)-V_{e^{-Nt}}(x)|\le4A$ and
$0\le r_{xy}\le8A$. Consequently,
\[
 [V_{e^{-Nt}}(y)-V_{e^{-Nt}}(x)]^2\le2(g_{e^{-Nt}}(x)\cdot v)^2+16Ar_{xy}.
\]
Using the same covariance bound,
\[
 \Gamma_{L_\theta}(V_{e^{-Nt}})\le8(1+d)N\|g_{e^{-Nt}}\|^2+16AR_{V_{e^{-Nt}}}.
\]
Taking expectations under $\mu_t$, we obtain
\[
 \E_{\mu_t}\Gamma_{L_\theta}(V_{e^{-Nt}})
 \le CN[1+\log(1+Ne^{-2Nt})].
\]
\end{proof}

\subsubsection{Proof of Proposition~\ref{prop:smooth-absorption}}


Corollary~\ref{cor:coverage-conormal} guarantees that for an absolute
$\gamma>0$,
\begin{equation}\label{eq:smooth-coverage}
 g_{e^{-Nt}}(x)\cdot b(x)\ge\gamma e^{-Nt}\sigma\cdot b(x).
\end{equation}
Also $g_{e^{-Nt}}\cdot W\ge0$, since $g_{e^{-Nt}}\in C$
and $W\in K$. By convexity of $\Phi_A$ and
$\nabla\Phi_A=p_A$,
\[
 (e^{-Nt}\sigma-x)\cdot g_{e^{-Nt}}(x)
 \ge V_{e^{-Nt}}(x)-\E_Z\Phi_A(Z)
 \ge -C[1+\log(1+Ne^{-2Nt})],
\]
where the last inequality uses $\Phi_A\ge0$ and
$\E_Z\Phi_A(Z)\le C[1+\log(1+Ne^{-2Nt})]$.

To relate $L_\theta V_{e^{-Nt}}$ to $b$, first allow all spin exchanges,
including those that leave $E_m$; write $L_\theta^{\rm free}$ for this
unrestricted generator. Its rate at an opposite spin pair $i,j$ is
$1+\frac{e^{-Nt}}{1+e^{-2Nt}}x_i(\sigma_j-\sigma_i)$.
Using $\sum_{j:x_j=-x_i}\sigma_j=-x_i(\sigma\cdot x)/2$
gives
\[
\begin{aligned}
 L_\theta^{\rm free}x
 &=-\left(N-\frac{e^{-Nt}}{1+e^{-2Nt}}(\sigma\cdot x)\right)x
   +\frac{e^{-Nt} N}{1+e^{-2Nt}}\sigma\\
 &=\frac{N}{1+e^{-2Nt}}(e^{-Nt}\sigma-x)
   +\frac{e^{-Nt}}{1+e^{-2Nt}}(\sigma\cdot x-Ne^{-Nt})x.
\end{aligned}
\]
Using
$\E_{\mu_t}(\sigma\cdot x-Ne^{-Nt})^2\le CN\log^3(n+1)$
and
$\E_{\mu_t}(g_{e^{-Nt}}\cdot x)^2
\le N\E_{\mu_t}\|g_{e^{-Nt}}\|^2\le CN[1+\log(1+Ne^{-2Nt})]$,
Cauchy--Schwarz and $[1+\log(1+Ne^{-2Nt})]\le C\log(n+1)$ give
\begin{equation}\label{eq:smooth-free-drift-error}
\begin{aligned}
 \E_{\mu_t}\bigl[g_{e^{-Nt}}\cdot L_\theta^{\mathrm{free}}x\bigr]
 &\ge -CN[1+\log(1+Ne^{-2Nt})]\\
 &\quad-Ce^{-Nt}\sqrt{N\log^3(n+1)}\sqrt{N[1+\log(1+Ne^{-2Nt})]}\\
 &\ge -CN[1+\log(1+Ne^{-2Nt})+e^{-Nt}\log^2(n+1)].
\end{aligned}
\end{equation}
We now put the boundary constraint back. Every rejected jump $v$ lowers
the path, so $g_{e^{-Nt}}\cdot v\le0$. Its heat-bath rate is at least $1-d$. When each proposed exchange has
rate one, rejecting these jumps adds $W+b$ to the drift. Therefore \eqref{eq:smooth-coverage} implies
\begin{equation}\label{eq:smooth-drift-lower}
\begin{aligned}
 \E_{\mu_t} g_{e^{-Nt}}\cdot L_\theta x
 &\ge(1-d)\gamma e^{-Nt}\E_{\mu_t}(\sigma\cdot b)\\
 &\quad-CN[1+\log(1+Ne^{-2Nt})+e^{-Nt}\log^2(n+1)].
\end{aligned}
\end{equation}

Apply \eqref{eq:reversible-cauchy-schwarz} with $L=L_\theta$. By
\eqref{eq:wmlsi-production-comparison} and \eqref{eq:smooth-gamma},
\[
 |\E_{\mu_t} L_\theta V_{e^{-Nt}}|\le C\sqrt{B_tN[1+\log(1+Ne^{-2Nt})]}.
\]
As $g_{e^{-Nt}}\cdot L_\theta x=-L_\theta V_{e^{-Nt}}+R_{V_{e^{-Nt}}}$,
\eqref{eq:smooth-drift-lower} and \eqref{eq:smooth-expected-bounds} yield
\[
\begin{aligned}
 (1-d)\gamma e^{-Nt}\E_{\mu_t}(\sigma\cdot b)
 &\le C\sqrt{B_tN[1+\log(1+Ne^{-2Nt})]}\\
 &\quad+CN[1+\log(1+Ne^{-2Nt})]+CNe^{-Nt}\log^2(n+1).
\end{aligned}
\]
For $e^{-Nt}\le1/2$, $d\le4/5$, so $(1-d)^{-1}\le5$ and
$(1-e^{-2Nt})^{-1}\le4/3$. Finally use
\[
C\sqrt{B_tN[1+\log(1+Ne^{-2Nt})]}
\le\varepsilon B_t+C_\varepsilon N[1+\log(1+Ne^{-2Nt})]
\]
to obtain
\eqref{eq:smooth-absorption}.

\subsection{Completion of the proof of Proposition~\ref{prop:entropy-bound}}

\subsubsection{Conditioning the product measure}\label{sec:normalization-new}

To compare $\nu_{T_n}$ with $\pi_n$, we first estimate $q_t(E_m)$.
Use $\alpha$ as the parameter, $q_\alpha^\sigma(x)=2^{-N}\prod_i(1+\alpha\sigma_i x_i),$ $Z_\alpha=q_\alpha^\sigma(E_m),$ $Z_*=q_{\alpha=0}^\sigma(E_m)=\frac{C_{m+1}}{4^m}.$ We use the basic Catalan bounds
\begin{equation}\label{eq:closure-catalan-bounds}
 \frac1{2(r+1)^{3/2}}\le\frac{C_r}{4^r}
                         \le\frac1{(r+1)^{3/2}}.
\end{equation}
Indeed, if $b_r=4^{-r}\binom{2r}{r}$, induction using
$b_{r+1}/b_r=(2r+1)/(2r+2)$ gives
$1/(2\sqrt r)\le b_r\le1/\sqrt{r+1}$ for $r\ge1$; the case $r=0$
is immediate.

\begin{lemma}\label{lem:normalization-new}
Uniformly in $\sigma\in E_m$ and $0\le\alpha\le1/2$,
\begin{equation}\label{eq:normalization-new}
 1\le \frac{q_\alpha^\sigma(E_m)}{Z_*}
      \le C(1+N\alpha^2).
\end{equation}
\end{lemma}

\begin{proof}
Changing an initial pair $(-,+)$ to $(+,-)$ increases the probability
of $E_m$: condition on the other output coordinates, and probability
$\alpha$ moves from $(-,+)$ to $(+,-)$, leaving the equal sign probabilities
unchanged. Raising the intervening prefixes cannot destroy membership in $E_m$.
Adjacent raising exchanges therefore reduce the bounds to the lowest
path $(-,+)^m$ and the highest path $(+)^m(-)^m$.

For the lowest path, the increment obtained from the \(r\)-th adjacent pair is $\frac{x_{2r-1}+x_{2r}}{2},$ $1\le r\le m,$
and has law $\alpha^2\delta_0+(1-\alpha^2)\eta,$ where
$\eta(1)=\eta(-1)=1/4$ and $\eta(0)=1/2$. Delete the zero increments arising from the \(\alpha^2\delta_0\) component, the remaining number of increments is \(J\sim\operatorname{Bin}(m,1-\alpha^2)\), and each remaining increment has law \(\eta\).
For $j$ independent increments $\xi_1,\ldots,\xi_j$
with law $\eta$, we have
\[
\mathbb P\!\left(
\sum_{\ell=1}^{k}\xi_\ell\ge0\ \text{for every }1\le k\le j,\ 
\sum_{\ell=1}^{j}\xi_\ell=0
\right)
=\frac{C_{j+1}}{4^j},
\]
and $\frac{C_{j+2}/4^{j+1}}{C_{j+1}/4^j}
=\frac{2j+3}{2j+6}<1.$ Deleting holding steps preserves $E_m$.  Since \(J\le m\) and \(j\mapsto C_{j+1}/4^j\) is decreasing, conditioning on \(J\) gives, for the lowest path,
\[
\mathbb P(E_m)
=
\mathbb E\!\left[\frac{C_{J+1}}{4^J}\right]
\ge
\frac{C_{m+1}}{4^m}
=
Z_*.
\]

For the highest path, if the output is $(x_1,\ldots,x_m;\,x_{m+1},\ldots,x_{2m}),$ replace the second block by $(-x_{2m},\ldots,-x_{m+1}).$ The two resulting blocks are independent walks of length \(m\), and each step in either walk is \(+1\) with probability $(1+\alpha)/2$.
The full path belongs to $E_m$ exactly when their endpoints agree and
both walks stay at least $-1$. Therefore
\[
 q_\alpha^{\rm top}(E_m)=\sum_{h\ge-1}a_m(h)^2,
\]
where $a_m(h)=\Pp_p(S_m=h,\min_{0\le j\le m}S_j\ge-1)$. By the reflection principle at level $-2$, for admissible
$h\ge-1$ and $k=(m+h)/2$,
\[
\begin{aligned}
a_m(h)
&=\left[\binom{m}{k}-\binom{m}{k+2}\right]
  p^k(1-p)^{m-k}\\
&=\frac{4(h+2)(m+1)}
        {(m+h+2)(m+h+4)}\,\mathbb P_p(S_m=h)\\
&\le\frac{4(h+2)}{m+1}\,\mathbb P_p(S_m=h).
\end{aligned}
\]

Fourier inversion for the $(S_m+m)/2$
gives, uniformly over $p\in[1/4,3/4]$,
\[
\sup_u\mathbb P_p(S_m=u)
\le\frac{1}{2\pi}\int_{-\pi}^{\pi}
[1-4p(1-p)\sin^2(t/2)]^{m/2}\,dt
\le\frac{C}{\sqrt{m+1}}.
\]
Consequently,
\[
\begin{aligned}
q_\alpha^{\rm top}(E_m)
&=\sum_{h\ge-1}a_m(h)^2\\
&\le\frac{16}{(m+1)^2}
 \left(\sup_u\mathbb P_p(S_m=u)\right)
 \E_p(S_m+2)^2\\
&\le\frac{C}{(m+1)^{5/2}}\E_p(S_m+2)^2\\
&\le\frac{C(1+m\alpha^2)}{(m+1)^{3/2}}.
\end{aligned}
\]


Here $\E_pS_m=m\alpha$ and $\operatorname{Var}_p(S_m)=m(1-\alpha^2)$.
Divide by the lower bound for $Z_*$ in \eqref{eq:closure-catalan-bounds}.
\end{proof}

Lemma~\ref{lem:normalization-new} lets us replace $\nu_{T_n}$ by $\pi_n$.

\begin{corollary}\label{cor:terminal-reference}
At $T=T_n$, uniformly in $n\ge3$ and $\sigma$,
\begin{equation}\label{eq:terminal-reference-L2}
 \E_{\pi_n}(\nu_T/\pi_n)^2\le C.
\end{equation}
Consequently, every law $\mu$ on $E_m$ satisfies
\begin{equation}\label{eq:terminal-entropy-transfer}
 D(\mu\Vert\pi_n)\le2D(\mu\Vert\nu_T)+C.
\end{equation}
\end{corollary}

\begin{proof}
Let $\theta=\operatorname{arctanh}\alpha$. Since
$\nu_\theta(x)\propto e^{\theta\sigma\cdot x}\pi_n(x)$ and
\[
 \E_{\pi_n}e^{\theta\sigma\cdot X}
   =(\cosh\theta)^N Z_\alpha/Z_*,
\]
we have
\[
 \E_{\pi_n}(\nu_\theta/\pi_n)^2
  =(1+\alpha^2)^N
     \frac{Z_{\tanh(2\theta)}/Z_*}{(Z_\alpha/Z_*)^2}
  \le C e^{N\alpha^2}(1+4N\alpha^2)
\]
when $\tanh(2\theta)\le1/2$. We used Lemma~\ref{lem:normalization-new}
and $\tanh(2\theta)\le2\alpha$. Since $Ne^{-2NT}$ is bounded and
$e^{-NT}\to0$, this proves \eqref{eq:terminal-reference-L2}, after
including finitely many small $n$ in the constant.
Finally, \eqref{eq:mu-bound} gives
\[
 \E_\mu\log(\nu_T/\pi_n)
 \le D(\mu\Vert\nu_T)+\log\E_{\pi_n}(\nu_T/\pi_n)^2.
\]
Add $D(\mu\Vert\nu_T)$ to both sides.
\end{proof}

\subsubsection{A bounded entropy at time $T_n$}\label{sec:closure}

Let $\beta_0>0$ be the constant in Corollary~\ref{cor:wmlsi-reference}
for $H=\operatorname{arctanh}(1/2)$. Choosing the parameter
\(\varepsilon\) sufficiently small in
Proposition~\ref{prop:smooth-absorption}, we obtain, whenever
\(e^{-Nt}\le 1/2\),
\begin{equation}
 c_t\E_{\mu_t}[\sigma\cdot b(X_t)]
 \le\tfrac12 B_t+CN[1+\log(1+Ne^{-2Nt})]+CNe^{-Nt}\log^2(n+1).
 \label{eq:closure-conormal}
\end{equation}
Choose $0<\kappa\le\min\{\beta_0/2,1/4\}$ and write
$z(t)=\log(q_t(E_m)/Z_*)$. Combining Corollary~\ref{cor:wmlsi-reference}
and \eqref{eq:closure-conormal} with \eqref{eq:input-reduced} gives
\begin{equation}\label{eq:closure-differential}
\begin{aligned}
 \frac{d}{dt}D(\mu_t\Vert\nu_t)
 &\le-\kappa nD(\mu_t\Vert\nu_t)+CN[1+\log(1+Ne^{-2Nt})]\\
 &\quad+CNe^{-Nt}\log^3(n+1)+c_t(F_D'(t)+2NF_D(t))+z'(t).
\end{aligned}
\end{equation}

The terms containing derivatives disappear if we subtract the corresponding
functions. Define
\[
\begin{aligned}
 \widehat H(t)&=D(\mu_t\Vert\nu_t)-z(t)-c_tF_D(t)\\
             &=H_0(t)+\log Z_*-c_tF_D(t).
\end{aligned}
\]

Lemma~\ref{lem:normalization-new} gives $z\ge0$, while
\eqref{eq:foundation-scalar-bounds} gives $|F_D|\le C\log^3(n+1)$. Also $c_t\le Ce^{-Nt},$ $c_t'=-\frac{Ne^{-Nt}(1+e^{-2Nt})}{(1-e^{-2Nt})^2},$ and $|c_t'|\le CNe^{-Nt}.$
Consequently \eqref{eq:closure-differential} becomes
\begin{equation}\label{eq:closure-corrected}
 \widehat H'(t)
 \le-\kappa n\widehat H(t)+CN\bigl[1+\log(1+Ne^{-2Nt})+e^{-Nt}\log^3(n+1)\bigr].
\end{equation}
Therefore,
\[
 -\kappa nz+[(2N-\kappa n)c_t-c_t']F_D
 \le CNe^{-Nt}\log^3(n+1).
\]

Set $s=1/n$ and $T=T_n$. For large enough $n$, $s<T$ and
$e^{-Ns}=e^{-N/n}<1/2$, so all the estimates apply on $[s,T]$.
\eqref{eq:input-entropy} gives
$\widehat H(s)\le C\log^4(n+1)$. Multiplying \eqref{eq:closure-corrected} by an
integrating factor yields
\begin{equation}\label{eq:closure-integral}
\begin{aligned}
 \widehat H(T)
 &\le C\log^4(n+1)e^{-\kappa n(T-s)}\\
 &\quad+CN\int_s^T e^{-\kappa n(T-t)}
        \bigl[1+\log(1+Ne^{-2Nt})+e^{-Nt}\log^3(n+1)\bigr]\,dt.
\end{aligned}
\end{equation}
Since $Ne^{-2NT}\le C$ and
$e^{-Nt}=e^{-NT}e^{N(T-t)}$, we have
$1+\log(1+Ne^{-2Nt})\le C[1+n(T-t)]$ for $s\le t\le T$. Hence
\begin{equation}\label{eq:closure-signal-integral}
\begin{aligned}
 &N\int_s^T e^{-\kappa n(T-t)}[1+\log(1+Ne^{-2Nt})]\,dt\\
 &\qquad\le CN\int_s^T e^{-\kappa n(T-t)}[1+n(T-t)]\,dt\le C.
\end{aligned}
\end{equation}

The other integral is bounded by
\begin{equation}\label{eq:closure-alpha-integral}
 N\int_s^T e^{-\kappa n(T-t)}e^{-Nt}\,dt
 \le\frac{N}{N-\kappa n}e^{-\kappa nT}
 \le Cn^{-\kappa/4}.
\end{equation}
Thus the $\widehat H(T)$ is bounded. Finally,
$z(T)\le C$ and $|c_TF_D(T)|\le Ce^{-NT}\log^3(n+1)=o(1)$. We conclude that
\begin{equation}\label{eq:closure-normalized-seed}
 \sup_{n\ge3}\sup_{\sigma\in E_m}
 D(\mu_{T_n}\Vert\nu_{T_n})<\infty.
\end{equation}

Corollary~\ref{cor:terminal-reference} proves Proposition~\ref{prop:entropy-bound} for all sufficiently large $n$. For the remaining
values of $n$, use $D(\mu_{T_n}\Vert\pi_n)\le\log|E_m|$.
\hfill$\square$


\section{The exact spectral gap}
\label{sec:exact-gap}

Since $I-K_n=-G_n/(2n^2)$,
it suffices to prove the following
Poincaré inequality
\begin{equation}\label{eq:gap-lower}
 -\langle f,G_nf\rangle_{\pi_n}
 \ge n\operatorname{Var}_{\pi_n}(f)
\end{equation}
for every $n\ge2$ and $f:\mathcal D_n\to\mathbb R$,
with equality for
$f\in\operatorname{span}\{1,\psi_L,\psi_R\}$.
We establish \eqref{eq:gap-lower} by induction on a more general
family of ballot paths.

Throughout this section, $U$ and $D$ denote up-steps and
down-steps, respectively, and all edge sums are over
unordered edges.

\subsection{Boundary eigenfunctions}
\label{sec:gap-boundary}

Following Najmias and Tetali~\cite[Proposition~A.1]{NT26},
consider the involution interchanging positions $2$ and $3$.
It preserves the Dyck constraint and is an automorphism of the exchange
graph. The block $UU$ is fixed by the involution,
and $DD$ is inadmissible. It therefore suffices to consider
the case $UD$.

The exchange of positions $2$ and $3$ contributes $2$
to $-G_n\psi_L$. Exchanging the $U$ at position $2$ with
any down-step beyond position $3$ is illegal, since it
would make the height at time $3$ negative.
The $D$ at position $3$ can be exchanged with each of the
$n-2$ subsequent up-steps, contributing $1$ each. Thus
\[
 -G_n\psi_L=n\psi_L.
\]
By reversal and interchange of up-steps and down-steps,
we also have $-G_n\psi_R=n\psi_R$.

For $n\ge3$, interchanging positions $2$ and $3$ in the
alternating path changes the sign of $\psi_L$ while
preserving the nonzero value of $\psi_R$.
Hence $\psi_L$ and $\psi_R$ are linearly independent.
For $n=2$, they coincide.

\subsection{Poincaré inequalities for ballot paths}
\label{sec:gap-ballot}

For integers $N\ge1$ and $0\le r\le N$, define
\[
 \Omega_{N,r}
 =\left\{S\subseteq[N]: |S|=r,\quad
 |S\cap[j]|\le\lceil j/2\rceil\quad(1\le j\le N)\right\}.
\]
By prepending an up-step and taking $S$ to be the set
of down-step positions in the remaining word,
we identify $\Omega_{N,r}$ with nonnegative paths of
length $N+1$ having $r$ down-steps.
In particular, deleting the first and last steps identifies
the Dyck path exchange graph with that on
$\Omega_{2n-2,n-1}$.

Let $S\sim T$ if $|S\mathbin{\triangle}T|=2$.
The Dirichlet form of the unit-rate exchange chain is
\[
 \mathcal E(f)=\frac1{|\Omega_{N,r}|}
 \sum_{\{S,T\}:\,S\sim T}(f(S)-f(T))^2.
\]

For $N=2r+h$, with $r\ge1$ and $h\ge0$, define $d(S)=\#\{i\notin S:S\cup\{i\}\in\Omega_{N,r+1}\}$ and the restricted Dirichlet form
\[
 \mathcal F(f)=\frac1{|\Omega_{N,r}|}
 \sum_{\substack{\{S,T\}:\,S\sim T\\
 S\cup T\in\Omega_{N,r+1}}}
 (f(S)-f(T))^2.
\]
Let $\nu(f)=\mathbb E[df]/\mathbb E d$ when
$\mathbb E d>0$, and $\nu(f)=\mathbb E f$ otherwise.
When $h=0$, we have $d=0$ and $\mathcal F(f)=0$.

\begin{proposition}\label{prop:gap-induction}
For every real function $f$ on $\Omega_{N,r}$,
\begin{equation}\label{eq:gap-ballot-poincare}
 \mathcal E(f)\ge(r+h+1)\operatorname{Var}(f).
\end{equation}
Moreover, if $h\ge1$, then
\begin{align}
 \mathcal F(f)
 &\ge \mathbb E\big[d(f-\nu(f))^2\big]
 +\frac{h(h+1)(r+h+2)}2
       \big(\nu(f)-\mathbb E f\big)^2,
 \label{eq:gap-extension}\\
 \mathcal E(f)+\frac{\mathcal F(f)}r
 &\ge (r+h+1)\operatorname{Var}(f)
 +\frac1r\mathbb E\big[d(f-\nu(f))^2\big]\notag\\
 &\qquad+\frac{h(h+1)(r+2)(r+3)}{2r}
       \big(\nu(f)-\mathbb E f\big)^2.
 \label{eq:gap-mixed}
\end{align}
\end{proposition}

Taking $(r,h)=(n-1,0)$ in
\eqref{eq:gap-ballot-poincare} gives \eqref{eq:gap-lower}.
\eqref{eq:gap-extension}
and \eqref{eq:gap-mixed} bound the difference between
the uniform and extension weighted means arising
in the induction.

\subsection{Energy decomposition by the last coordinate}
\label{sec:gap-square}

We prove Proposition~\ref{prop:gap-induction} by induction
on $N$. By the reflection principle, for $N=2r+h$ and $h\ge-1$,
\begin{equation}\label{eq:gap-count}
 |\Omega_{N,r}|
 =\binom{N+1}{r}-\binom{N+1}{r-1}
 =\frac{h+2}{r+h+2}\binom{N+1}{r}.
\end{equation}
Double counting admissible extensions gives, for $h\ge1$,
\[
 \mathbb E d
 =\frac{(r+1)|\Omega_{N,r+1}|}{|\Omega_{N,r}|}
 =\frac{h(r+h+2)}{h+2}.
\]

\paragraph{Base case.}
For $r=1$, the exchange graph is complete on $N=h+2$
vertices, so $\mathcal E(f)=N\operatorname{Var}(f)$.

For $h\ge1$, the graph defining $\mathcal F$ is obtained
from the complete graph by deleting the edge between
$\{1\}$ and $\{2\}$. Thus $d(\{i\})=N-2$ for $i=1,2$
and $d(\{i\})=N-1$ otherwise.
Separating the first two vertices from the remaining ones
and expanding the quadratic forms yields
\begin{align}
 &\mathcal F(f)-\mathbb E\big[d(f-\nu(f))^2\big]\notag\\
 &\quad=\frac1N\sum_{i=3}^N
 \left(f(\{i\})-\frac1{N-2}\sum_{j=3}^N f(\{j\})\right)^2
 +N(N+1)(N-2)\big(\nu(f)-\mathbb E f\big)^2.
 \label{eq:gap-rank-one}
\end{align}
Since $N=h+2$ and
\[
 h(h+2)(h+3)\ge
 \max\left\{
 \frac{h(h+1)(h+3)}2,\,
 6h(h+1)
 \right\}
\]
for $h\ge1$, both \eqref{eq:gap-extension} and
\eqref{eq:gap-mixed} follow.

\paragraph{The induction step.}
Let $r\ge2$. The sets not containing $N$ form
$\Omega_{N-1,r}$, while those containing $N$ are
identified with $\Omega_{N-1,r-1}$ by deleting $N$.
Define the restrictions $f_0(S)=f(S),$ for $S\in\Omega_{N-1,r},$ and define $f_1(T)=f(T\cup\{N\}),$ for $T\in\Omega_{N-1,r-1}.$ 
The counting
formula gives
\begin{equation}\label{eq:gap-sizes}
 \frac{|\Omega_{N-1,r}|}{|\Omega_{N,r}|}
 =\frac{(h+1)(r+h+2)}{(h+2)(2r+h+1)},
 \qquad
 \frac{|\Omega_{N-1,r-1}|}{|\Omega_{N,r}|}
 =\frac{r(h+3)}{(h+2)(2r+h+1)}.
\end{equation}
The hypothesis~\eqref{eq:gap-ballot-poincare}
gives Poincaré constants at least $r+h+1$ on
$\Omega_{N-1,r-1}$ and, for $h\ge1$, at least $r+h$
on $\Omega_{N-1,r}$. If $h=0$, every set in $\Omega_{2r-1,r}$
contains $2r-1$, by the constraint at $2r-2$. Deleting this forced
coordinate gives $\Omega_{2r-2,r-1}$, with the same exchange graph and
target $r$.

Subtract a constant from $f$ so that $\mathbb{E}_{N-1,r}f_0=0$. Define
the incidence operator from functions on $\Omega_{N-1,r-1}$ to functions
on $\Omega_{N-1,r}$ by $ (Mu)(S)=\sum_{i\in S}u(S\setminus\{i\}).$ The row sums are $r$ and its column sums are $d_{N-1,r-1}$. In particular,
\begin{equation}\label{eq:gap-incidence}
 |\Omega_{N-1,r-1}|\,\mathbb{E}_{N-1,r-1}d_{N-1,r-1}
 =r|\Omega_{N-1,r}|.
\end{equation}

\begin{lemma}\label{lem:gap-cross}
The exchanges between the two families satisfy
\begin{align}
 &\frac1{|\Omega_{N-1,r}|}
   \sum_{S\in\Omega_{N-1,r}}\sum_{i\in S}
       \big(f_0(S)-f_1(S\setminus\{i\})\big)^2\notag\\
 &=\operatorname{Var}_{N-1,r}(f_0)
   +r\big[\nu_{N-1,r-1}(f_1)\big]^2\notag\\
 &\quad+\frac{|\Omega_{N-1,r-1}|}{(r-1)|\Omega_{N-1,r}|}
   \Bigl\{\mathcal F_{N-1,r-1}(f_1)\notag\\
 &\hspace{40mm}
   -\mathbb{E}_{N-1,r-1}\big[
      d_{N-1,r-1}(f_1-\nu_{N-1,r-1}(f_1))^2\big]\Bigr\}\notag\\
 &\quad+(r-1)\mathbb{E}_{N-1,r}\left[
   \left(f_0-\frac{Mf_1-r\nu_{N-1,r-1}(f_1)}{r-1}\right)^2
   \right].
 \label{eq:gap-cross}
\end{align}
\end{lemma}
\begin{proof}
For each $S\in\Omega_{N-1,r}$, its $r$ one element deletions form a
clique in the graph defining $\mathcal F_{N-1,r-1}$. Every edge of this
graph belongs to exactly one such clique, determined by the union of
its endpoints. Summing the
\[
 \sum_{i<j}(u_i-u_j)^2
 =r\sum_i u_i^2-\left(\sum_i u_i\right)^2
\]
over the cliques indexed by $S\in\Omega_{N-1,r}$ gives,
for every function $u$ on $\Omega_{N-1,r-1}$,
\begin{equation}\label{eq:your-label}
\begin{aligned}
|\Omega_{N-1,r-1}|\mathcal F_{N-1,r-1}(u)
 &=r|\Omega_{N-1,r-1}|\,
   \mathbb{E}_{N-1,r-1}[d_{N-1,r-1}u^2]\\
 &\quad-|\Omega_{N-1,r}|\,
   \mathbb{E}_{N-1,r}[(Mu)^2].
\end{aligned}
\end{equation}
By the column sums of $M$ and \eqref{eq:gap-incidence},
\begin{equation}\label{eq:expectation}
 \mathbb{E}_{N-1,r}
 \big[Mf_1-r\nu_{N-1,r-1}(f_1)\big]=0.
\end{equation}
Applying \eqref{eq:your-label} to
$u=f_1-\nu_{N-1,r-1}(f_1)$, and using
\eqref{eq:expectation} and $\mathbb{E}_{N-1,r}f_0=0$,
we obtain \eqref{eq:gap-cross} by expanding the square
on its right-hand side.
\end{proof}

\subsection{The induction}
\label{sec:gap-induction}
Decomposing the Dirichlet form according to the last coordinate
and applying the law of total variance, together with Lemma~\ref{lem:gap-cross}, gives

\begin{align}
 &\frac{|\Omega_{N,r}|}{|\Omega_{N-1,r}|}
   \big[\mathcal E(f)-(r+h+1)\operatorname{Var}(f)\big]\notag\\
 &=\mathcal E_{N-1,r}(f_0)
   -(r+h)\operatorname{Var}_{N-1,r}(f_0)\notag\\
 &\quad+\frac{|\Omega_{N-1,r-1}|}{|\Omega_{N-1,r}|}
   \Biggl[\mathcal E_{N-1,r-1}(f_1)
   -(r+h+1)\operatorname{Var}_{N-1,r-1}(f_1)\notag\\
 &\hspace{26mm}+\frac1{r-1}\Bigl\{
     \mathcal F_{N-1,r-1}(f_1)
     -\mathbb{E}_{N-1,r-1}\big[
       d_{N-1,r-1}(f_1-\nu_{N-1,r-1}(f_1))^2\big]
     \Bigr\}\Biggr]\notag\\
 &\quad+r\big[\nu_{N-1,r-1}(f_1)\big]^2
   -(r+h+1)\frac{|\Omega_{N-1,r-1}|}{|\Omega_{N,r}|}
      \big[\mathbb{E}_{N-1,r-1}f_1\big]^2\notag\\
 &\quad+(r-1)\mathbb{E}_{N-1,r}\left[
   \left(f_0-\frac{Mf_1-r\nu_{N-1,r-1}(f_1)}{r-1}\right)^2
   \right].
 \label{eq:gap-energy-recursion}
\end{align}

Apply~\eqref{eq:gap-ballot-poincare} to $f_0$ and~\eqref{eq:gap-mixed} to $f_1$.
Substituting~\eqref{eq:gap-sizes}, we bound the right-hand
side of~\eqref{eq:gap-energy-recursion} from below by
the last square in~\eqref{eq:gap-energy-recursion}
plus the left-hand side of~\eqref{eq:gap-scalar-basic}
evaluated at
\[
 (x,z)=
 \big(\mathbb E_{N-1,r-1}f_1,\,
      \nu_{N-1,r-1}(f_1)\big).
\]
Both are nonnegative, proving~\eqref{eq:gap-ballot-poincare}
and completing the induction step for $h=0$.

\paragraph{The two auxiliary inequalities.}
Now take $h\ge1$. Every cross edge has admissible union. On a set not
containing $N$, the extension degree is $d_{N-1,r}+1$; on a set
containing $N$, it is $d_{N-1,r-1}$ after deleting $N$. Split the
restricted energy according to these two families, subtract the
corresponding weighted second moments, and use
\[
 \mathbb{E}\big[d(f-\nu(f))^2\big]
 =\mathbb{E}[df^2]-(\mathbb{E}d)\nu(f)^2.
\]
Lemma~\ref{lem:gap-cross} then gives
\begin{align}
 &\frac{|\Omega_{N,r}|}{r|\Omega_{N-1,r}|}
   \Bigl\{\mathcal F(f)-\mathbb{E}\big[d(f-\nu(f))^2\big]\Bigr\}\notag\\
 &=\frac1r\Bigl\{\mathcal F_{N-1,r}(f_0)
   -\mathbb{E}_{N-1,r}\big[
      d_{N-1,r}(f_0-\nu_{N-1,r}(f_0))^2\big]\Bigr\}\notag\\
 &\quad+\frac{|\Omega_{N-1,r-1}|}{(r-1)|\Omega_{N-1,r}|}
   \Bigl\{\mathcal F_{N-1,r-1}(f_1)\notag\\
 &\hspace{40mm}
   -\mathbb{E}_{N-1,r-1}\big[
      d_{N-1,r-1}(f_1-\nu_{N-1,r-1}(f_1))^2\big]\Bigr\}\notag\\
 &\quad-\frac{\mathbb{E}_{N-1,r}d_{N-1,r}}r
      \big[\nu_{N-1,r}(f_0)\big]^2
   +\frac{|\Omega_{N,r}|\,\mathbb{E}d}{r|\Omega_{N-1,r}|}\nu(f)^2\notag\\
 &\quad+\frac{r-1}{r}\mathbb{E}_{N-1,r}\left[
   \left(f_0-\frac{Mf_1-r\nu_{N-1,r-1}(f_1)}{r-1}\right)^2
   \right].
 \label{eq:gap-extension-recursion}
\end{align}
Since $\mathbb{E}_{N-1,r}f_0=0$, the two means of $f$ satisfy
\begin{equation}
\begin{aligned}
\mathbb{E}f
&=\frac{r(h+3)}{(h+2)(2r+h+1)}
   \mathbb{E}_{N-1,r-1}f_1,\\
\nu(f)
&=\frac{(h-1)(r+h+1)\nu_{N-1,r}(f_0)
        +r(h+1)\nu_{N-1,r-1}(f_1)}{h(2r+h+1)}.
\end{aligned}
\label{eq:expectation_nu}
\end{equation}
The second identity follows from~\eqref{eq:gap-incidence} and $\mathbb E_{N-1,r}d_{N-1,r}
 =\frac{(h-1)(r+h+1)}{h+1}.$
When $h=1$, we have $d_{N-1,r}=0$,
$\mathcal F_{N-1,r}(f_0)=0$ and $\nu_{N-1,r}(f_0)=0$,
so~\eqref{eq:gap-mixed} on $\Omega_{N-1,r}$
reduces to~\eqref{eq:gap-ballot-poincare}.

Apply \eqref{eq:gap-extension} in the two smaller families to the first
two terms on the right of \eqref{eq:gap-extension-recursion}. Substituting
\eqref{eq:expectation_nu}, we have
\eqref{eq:gap-scalar-first}, evaluated at
\begin{equation*}
 \big(\mathbb{E}_{N-1,r-1}f_1,
       \nu_{N-1,r-1}(f_1),
       \nu_{N-1,r}(f_0)\big).
\end{equation*}
It gives \eqref{eq:gap-extension} on $\Omega_{N,r}$ after multiplication
by $r|\Omega_{N-1,r}|/|\Omega_{N,r}|$.

Adding~\eqref{eq:gap-energy-recursion}
and~\eqref{eq:gap-extension-recursion},
we apply~\eqref{eq:gap-mixed} to $f_0$
and both~\eqref{eq:gap-mixed} and~\eqref{eq:gap-extension}
to $f_1$, since
\[
 \mathcal F_{N-1,r-1}(f_1)
 -\mathbb E_{N-1,r-1}
 \left[d_{N-1,r-1}
 (f_1-\nu_{N-1,r-1}(f_1))^2\right]
\]
occurs twice with coefficient $1/(r-1)$.
Applying~\eqref{eq:gap-scalar-second} with the same
$(x,z,w)$ and multiplying by
$|\Omega_{N-1,r}|/|\Omega_{N,r}|$
gives~\eqref{eq:gap-mixed} on $\Omega_{N,r}$.


\subsection{The scalar inequalities}
\label{sec:gap-scalar}
\begin{lemma}\label{lem:gap-basic-scalar}
For $r\ge2$, $h\ge0$, and real $x,z$,
\begin{align}
 &rz^2-\frac{r(r+h+1)(h+3)}{(h+2)(2r+h+1)}x^2+\frac{r(h+2)(h+3)(r+1)(r+2)}{2(r-1)(r+h+2)}(x-z)^2
 \ge0.
 \label{eq:gap-scalar-basic}
\end{align}
For $h>0$, equality requires $x=z=0$. For $h=0$, equality together
with $x=0$ requires $z=0$.
\end{lemma}
\begin{proof}
The expression on the left of \eqref{eq:gap-scalar-basic} equals
\begin{align}
 &\frac{r(h+1)(r-1)}{(h+2)(2r+h+1)}
 \left(z-\frac{(r+h+1)(h+3)}{(h+1)(r-1)}(x-z)\right)^2\notag\\
 &\qquad+\frac{hr^2(h+3)(hr+3h+3r+5)}
 {2(r-1)(h+1)(r+h+2)}(x-z)^2.
 \label{eq:gap-scalar-basic-square}
\end{align}
The first coefficient is positive, and the second is positive for
$h>0$ and zero for $h=0$. Both the inequality and its equality
conditions follow.
\end{proof}

\begin{lemma}\label{lem:gap-forms}
For $r\ge2$, $h\ge1$, and real $x,z,w$, the following inequalities hold:
\begin{align}
 &\frac{(h-1)^2(h+2)(h+r+1)}{2r(h+1)}w^2
 +\frac{\big[(h-1)(h+r+1)w+r(h+1)z\big]^2}
 {rh(h+1)(h+2r+1)}\notag\\
 &\qquad+\frac{r(h+2)(h+3)}{2(r-1)}(x-z)^2\notag\\
 &\quad\ge
 \frac{\big[(h+2)(h-1)(h+r+1)w+r(h+1)(h+2)z-hr(h+3)x\big]^2}
 {2rh(h+2)(h+2r+1)},
 \label{eq:gap-scalar-first}
\end{align}
and
\begin{align}
 &\frac{(h-1)\big[h(h+1)(r+2)(r+3)-2(h+r+1)\big]}{2r(h+1)}w^2
 +\frac{\big[(h-1)(h+r+1)w+r(h+1)z\big]^2}
 {rh(h+1)(h+2r+1)}\notag\\
 &\qquad+r z^2-
 \frac{r(h+r+1)(h+3)}{(h+2)(h+2r+1)}x^2
 +\frac{r(h+2)(h+3)\big[(r+2)^2+h\big]}
 {2(r-1)(h+r+2)}(x-z)^2\notag\\
 &\quad\ge
 \frac{(r+2)(r+3)\big[(h+2)(h-1)(h+r+1)w+r(h+1)(h+2)z-hr(h+3)x\big]^2}
 {2rh(h+2)(h+r+2)(h+2r+1)}.
 \label{eq:gap-scalar-second}
\end{align}
\end{lemma}
\begin{proof}
The left side of \eqref{eq:gap-scalar-first} minus its right side is exactly
\[
 \frac{r(h+3)}{(h+2)(h+2r+1)}x^2
 +\frac{h+r+1}{2r(r-1)(h+2r+1)}
 \big[r(h+3)(x-z)+(h-1)(r-1)w\big]^2.
\]
This proves the first inequality directly.

For the second inequality first take $h>1$. Its displayed coefficient
of $w^2$ is positive. The last three terms on its left side form a
quadratic form in $(x,z)$ with positive $z^2$ coefficient and determinant
\[
 \frac{r^2(h+3)
 \big[h(h+3)r^2+2(2h^2+4h+1)r+(h+1)(h+2)^2\big]}
 {2(h+2)(h+r+2)(h+2r+1)}>0.
\]
Consequently the whole left side is positive definite. The right side is
a positive multiple of one squared linear form. The coefficient matrix
of their difference is therefore congruent to the identity minus a
positive semidefinite matrix of rank one. Such a matrix is positive semidefinite
if and only if its determinant is nonnegative.

In the order $(x,z,w)$, the determinant is
\begin{equation}\label{eq:gap-det}
 \frac{r(h-1)^2(h+3)(r+1)}
 {4h(h+2)(r-1)(h+r+2)^2(h+2r+1)^2}
 \sum_{i,j=0}^{5}c_{ij}(h-1)^i(r-1)^j,
\end{equation}
where the rows and columns of the following matrix start at zero:
\[
 (c_{ij})=
 \begin{pmatrix}
1080&1692&1074&348&58&4\\
6738&11148&7227&2316&371&24\\
4853&7069&3822&945&105&4\\
1269&1695&790&147&9&0\\
135&207&104&19&1&0\\
5&13&7&1&0&0
 \end{pmatrix}.
\]
All the coefficients are nonnegative, and $c_{00}>0$. For $h=1$, the difference between the two sides of
\eqref{eq:gap-scalar-second} reduces to
\[
 \frac{2r(2r+3)(r^2+4r+7)}
 {(r-1)(r+1)(r+3)}(x-z)^2\ge0.
\]
\end{proof}

\subsection{Equality and the exact multiplicity}
\label{sec:gap-equality}
Taking $(h,r)=(0,n-1)$ in \eqref{eq:gap-ballot-poincare}
and using Section~\ref{sec:gap-boundary}, we obtain
$\operatorname{gap}(K_n)=1/(2n)$. To determine the multiplicity, we bound the dimension
of the space of equality cases in
\eqref{eq:gap-ballot-poincare} modulo constants.
For $r\ge2$, we normalize $f$ by
$\mathbb{E}_{N-1,r}f_0=0$.

Suppose equality holds. In the proof using
\eqref{eq:gap-energy-recursion}, every discarded term is nonnegative.
If $h\ge1$, the equality conditions in
\eqref{eq:gap-scalar-basic} give
\[
 \mathbb{E}_{N-1,r-1}f_1=\nu_{N-1,r-1}(f_1)=0.
\]
For $h=0$, the same conclusion holds on the subspace defined by
$\mathbb{E}_{N-1,r-1}f_1=0$. Equality in the remaining terms of
\eqref{eq:gap-energy-recursion} then gives
\begin{align*}
 \mathcal E_{N-1,r-1}(f_1)
 &=(r+h+1)\operatorname{Var}_{N-1,r-1}(f_1),\\
 \mathcal F_{N-1,r-1}(f_1)
 &=\mathbb{E}_{N-1,r-1}[d_{N-1,r-1}f_1^2],\\
 f_0&=\frac{Mf_1}{r-1}.
\end{align*}

Since $f_0$ is determined by $f_1$, the restriction
$f\mapsto f_1$ is injective on this subspace.

For $h\ge1$ and $r\ge2$, this proves by induction on $r$ that the
equality space modulo constants has dimension at most one. When $r=2$,
$f_1$ is a function on $\Omega_{N-1,1}$.
Using $\mathbb E_{N-1,1}f_1=\nu_{N-1,1}(f_1)=0$ and $\mathcal F_{N-1,1}(f_1)
 =\mathbb E_{N-1,1}[d_{N-1,1}f_1^2],$ \eqref{eq:gap-rank-one} gives $f_1(\{1\})=-f_1(\{2\}),$ and $f_1(\{i\})=0\quad (3\le i\le N-1).$ For $r>2$, $f_1$ attains equality in
\eqref{eq:gap-ballot-poincare} on $\Omega_{N-1,r-1}$,
whose height parameter is $h+1$.
By the induction hypothesis, the centered equality space
on $\Omega_{N-1,r-1}$ has dimension at most one.

For $h=0$, imposing $\mathbb{E}_{N-1,r-1}f_1=0$ has codimension at most
one. The same restriction argument bounds the dimension of this
subspace by one, using \eqref{eq:gap-rank-one} if $r=2$. Hence the full
equality space modulo constants has dimension at most two.

For $n\ge3$, $\psi_L$ and $\psi_R$ are linearly independent
equality cases, so the dimension is exactly two.
For $n=2$, the exchange graph consists of a single unit-rate
edge, and $\psi_L=\psi_R$ spans the centered functions. On centered
functions on $\mathcal D_n$, the difference in \eqref{eq:gap-lower}
is the quadratic form of $-G_n-nI$. Its nullspace is therefore the
eigenspace of $-G_n$ at $n$. Since $I-K_n=-G_n/(2n^2)$, the smallest
positive eigenvalue of $I-K_n$ is $1/(2n)$, with eigenspace
$\operatorname{span}\{\psi_L,\psi_R\}$.
\qed

\appendix

\section{Proof of Theorem~\ref{thm:wmlsi-main}}\label{sec:weighted-proof}

We prove Theorem~\ref{thm:wmlsi-main} with the notation of
Section~\ref{sec:wmlsi}: $\nu(x)=W(x)/Z$, $W(x)=e^{\sum_i a_ix_i}$,
and $|a_i|\le H$. It suffices to consider $f>0$.

Fixing the height at a position makes the two portions of the path
independent, but leaves functions of that height unchanged. We use two
separated positions to prove that
\[
 \Ent_\nu(f)\le C_H\sum_{k\in\{\lfloor2n/3\rfloor,\,\lceil4n/3\rceil\}}
 \bigl[\Ent_\nu(f)-\Ent_\nu(\mathbb E_\nu[f\mid H_k])\bigr].
\]
Within each fixed height class, we bound entropy using families of
more than $n/3$ paths, any two differing by one exchange. Their size
supplies the factor $n$.

\begin{figure}[H]
\centering
\begin{tikzpicture}[x=.5cm,y=.45cm,font=\small]
\fill[blue!4] (0,0) rectangle (8,7.4);
\fill[gray!8] (8,0) rectangle (16,7.4);
\fill[blue!4] (16,0) rectangle (24,7.4);
\draw[gray!60,->] (0,0)--(24.7,0);
\draw[gray!60,->] (0,0)--(0,7.7);
\draw[gray!55,dotted] (12,0)--(12,7.2);
\draw[gray!80,dashed] (8,0)--(8,7.2) (16,0)--(16,7.2);
\draw[blue!65!black,line width=1.1pt] (0,0)--(1,1)--(2,2)--(3,1)--(4,2)--(5,3)--(6,2)--(7,3)--(8,4)--(9,5)--(10,6)--(11,7)--(12,6)--(13,5)--(14,4)--(15,3)--(16,4)--(17,3)--(18,4)--(19,3)--(20,2)--(21,3)--(22,2)--(23,1)--(24,0);
\fill[blue!65!black] (8,4) circle(2.5pt) (16,4) circle(2.5pt);
\node[above left] at (8,4.15) {$H_{k_-}$};
\node[above right] at (16,4.15) {$H_{k_+}$};
\node[below] at (0,0) {$0$};
\node[below] at (8,0) {$k_-=8$};
\node[below] at (12,0) {$n=12$};
\node[below] at (16,0) {$k_+=16$};
\node[below] at (24,0) {$2n=24$};
\node[anchor=south] at (12,7.65) {Two separated observations of the same path};
\end{tikzpicture}
\caption{The two conditioning sites $k_-=\lfloor 2n/3\rfloor$
and $k_+=2n-k_-$ for the entropy factorization.}
\label{fig:two-cuts}
\end{figure}
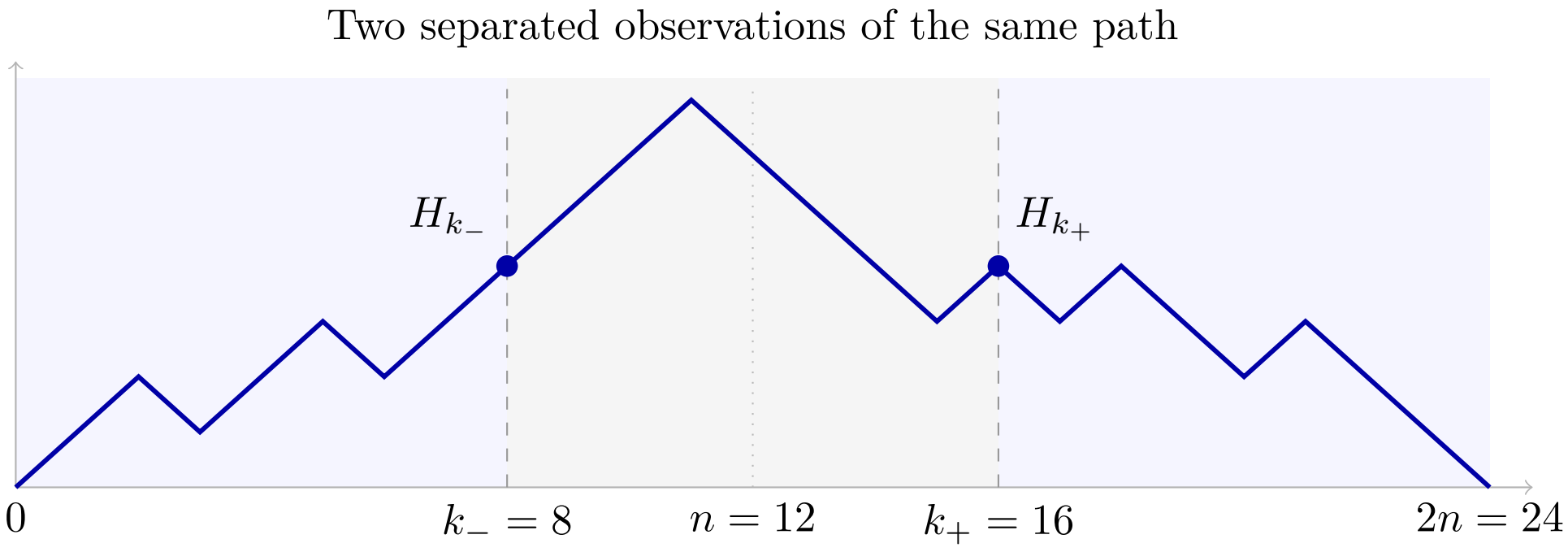

Figure~\ref{fig:two-cuts} shows the two positions.

\subsection{Matroid log-concavity and entropy contraction}

The down-step sets of nonnegative paths of length $s$ are
the independent sets of the matroid
\[
 \mathcal I_s=\{I\subseteq[s]:|I\cap[j]|\le\lfloor j/2\rfloor
                         \text{ for all }1\le j\le s\}.
\]
The family $\mathcal I_s$ is closed under taking subsets.
To verify augmentation, suppose $I,J\in\mathcal I_s$ and
$|I|<|J|$. If no element of $J\setminus I$ can be added
to $I$, then each belongs to a prefix $[j]$ with
$|I\cap[j]|=\lfloor j/2\rfloor$.
The largest such prefix contains $J\setminus I$ and satisfies
$|J\cap[j]|\le|I\cap[j]|$, which implies $|J|\le|I|$,
a contradiction.
The rank is $\lfloor s/2\rfloor$, and for
$0\le q\le\lfloor s/2\rfloor$, the sets of size at most $q$
form its rank-$q$ truncation.

For a matroid $([s],\mathcal I)$ and positive weights
$w_1,\ldots,w_s$, write $w(I)=\prod_{i\in I}w_i$ and
$I_q=\sum_{I\in\mathcal I,\,|I|=q}w(I)$.
The weighted form of Mason's ultra-log-concavity inequality is
\begin{equation}\label{eq:wmlsi-mason}
 I_q^2\ge\frac{q+1}{q}\frac{s-q+1}{s-q}I_{q-1}I_{q+1},
 \qquad 1\le q<s.
\end{equation}
By~\cite[Theorem~4.1 and Lemma~2.2]{mason},
the polynomial
$\sum_{I\in\mathcal I}y^{s-|I|}\prod_{i\in I}z_i$
is completely log-concave, and so is its restriction
under $z_i=w_i z$.
%
%
%
Their result says that every derivative in nonnegative directions is
log concave, also after a nonnegative substitution. Substitute $z_i=w_i z$
and differentiate $s-q-1$ times in $y$ and $q-1$ times in $z$.
The resulting quadratic has nonnegative discriminant;
cancelling its factorial coefficients gives \eqref{eq:wmlsi-mason}.

Let $\mu(B)=w(B)/Z_0$ on the rank-$q$ bases.
 Assume first that \(q\ge2\). Let \(B\sim\mu\), and remove a
uniformly chosen element from \(B\), obtaining a \((q-1)\)-set \(T\).
Then $\mathbb P(T)
=\frac{w(F_T)}{qZ_0},$ where $F_T=\{B:B\text{ is a basis and }T\subset B\}.$ For a weighted family \(F\), write
\(w(F)=\sum_{x\in F}w(x)\), and set
\[\mathbb E_F^w(f)
=
\sum_{x\in F}w(x)f(x)
\log\frac{f(x)}{\overline f_F}.
\]
where $\overline f_F
=
\frac{\sum_{x\in F}w(x)f(x)}{w(F)}.$ Conditionally on $T$, the law of $B$ is the weighted law on $F_T$.
The entropy contraction under deletion of
Cryan--Guo--Mousa~\cite[Lemma~11]{cgm}
and the entropy chain rule give
\begin{equation}\label{eq:entropy-difference-decomposition}
 \operatorname{Ent}_{\mu}(f)
 \le \frac{1}{Z_0}\sum_T E^w_{F_T}(f).
\end{equation}


The unnormalized entropy admits the variational representation
\begin{equation}\label{eq:wmlsi-family-variational}
 \EE_F^w(f)=\inf_{c>0}\sum_{x\in F}w(x)
       \left[f(x)\log\frac{f(x)}c-f(x)+c\right],
\end{equation}
with the minimum attained at $c=\overline f_F$
for nonempty $F$.
Since each summand is nonnegative,
$\EE_A^w(f)\le\EE_F^w(f)$ whenever $A\subseteq F$. Let $R$ be the rank of the matroid,
$w_{\min}=\min_iw_i$, and $w_{\max}=\max_iw_i$.
For $0\le q<R$,
\begin{equation}\label{eq:wmlsi-extension}
 w_{\min}\frac{R-q}{q+1}\le\frac{I_{q+1}}{I_q}
 \le w_{\max}\frac{s-q}{q+1}.
\end{equation}
Every independent set of size $q$ extends to a basis,
so the number of admissible extensions is between
$R-q$ and $s-q$.


\subsection{A one-dimensional log-Sobolev inequality}

We will apply the following lemma to the height at a fixed position.

\begin{lemma}\label{lem:wmlsi-hardy}
Let $\rho$ be a strictly positive probability distribution on
$\{0,\ldots,D\}$ and suppose $\log\frac{\rho_i^2}{\rho_{i-1}\rho_{i+1}}\ge\delta,$ $0<\delta\le1.$ Choose $b$ where $\rho_b$ is largest, and put
$V_* =\max_i\log(\rho_b/\rho_i)$. Then, for every real-valued $v$,
\begin{equation}\label{eq:wmlsi-hardy}
 \Ent_\rho(v^2)\le C(\delta^{-1}+D+V_*)
 \sum_{i=0}^{D-1}\min(\rho_i,\rho_{i+1})(v_{i+1}-v_i)^2.
\end{equation}
\end{lemma}

\begin{proof}
Set $c_i=\min(\rho_i,\rho_{i+1})$, $0\le i<D$.
The discrete upper bound of Barthe--Roberto
\cite{barthe-roberto},
which holds for any splitting point $b$, gives
\[
 \operatorname{Ent}_{\rho}(v^2)
 \le 4\max(B_-,B_+)
       \sum_{i=0}^{D-1}c_i(v_{i+1}-v_i)^2,
\]
where
\[
 B_+
 =
 \max_{b<j\le D}
 \rho([j,D])
 \log\left(1+\frac{e^2}{\rho([j,D])}\right)
 \sum_{i=b}^{j-1}c_i^{-1},
\]
and $B_-$ is defined by reflection, with empty maxima
interpreted as zero.

On the right of \(b\),  the increments of \(j\mapsto\log(\rho_b/\rho_{b+j})\) are
nonnegative and increase by at least \(\delta\). Thus
\begin{equation}\label{eq:log-rho-inequality}
\log\frac{\rho_b}{\rho_{b+j}}
\ge\frac{\delta j(j-1)}2,
\end{equation} applying \eqref{eq:log-rho-inequality} on both
sides of the mode also gives \(\rho_b^{-1}\le C\delta^{-1/2}\).

If \(\log(\rho_b/\rho_{b+j})\le1\), then
\(j\le1+\sqrt{2/\delta}\) and
\(\sum_{r=1}^j\rho_{b+r}^{-1}
\le j\rho_b^{-1}e^{\log(\rho_b/\rho_{b+j})}\le C/\delta\). The corresponding term in $B_+$ is therefore bounded
by $C/\delta$.

If $\log(\rho_b/\rho_{b+j})\ge1$, convexity gives
\[
 \log\frac{\rho_b}{\rho_{b+r}}
 \le\frac{r}{j}\log\frac{\rho_b}{\rho_{b+j}},
 \qquad 0\le r\le j,
\]
and
\[
 \log\frac{\rho_{b+j}}{\rho_{b+r}}
 \ge\frac{r-j}{j}\log\frac{\rho_b}{\rho_{b+j}},
 \qquad j\le r\le D-b.
\] Summing geometric series therefore
yields
\[
 \rho_{b+j}\sum_{r=1}^j\rho_{b+r}^{-1}\le 1+j/\log(\rho_b/\rho_{b+j}),\quad \text{and} \quad
 T:=\frac{\rho([b+j,D])}{\rho_{b+j}}\le 1+j/\log(\rho_b/\rho_{b+j}).
\]

 Since
\(\log(1/\rho([b+j,D]))
=\log(\rho_b/\rho_{b+j})+\log(\rho_b^{-1})-\log T\) and
\(T\log(\frac{1+j/\log(\rho_b/\rho_{b+j})}{T})\le \frac{1+j/\log(\rho_b/\rho_{b+j})}{e}\),
\[
\begin{aligned}
&\rho([b+j,D])
 \log\left(1+\frac{e^2}{\rho([b+j,D])}\right)
 \sum_{r=1}^{j}\rho_{b+r}^{-1}
\\
&\qquad\le
 C\left(1+\frac{j}{\log(\rho_b/\rho_{b+j})}\right)^2
 \left\{
  1+\log\frac{\rho_b}{\rho_{b+j}}
  +\log_+\left(
    \frac{\rho_b^{-1}}
         {1+j/\log(\rho_b/\rho_{b+j})}
  \right)
 \right\}.
\end{aligned}
\]

Finally,
\begin{equation}
(1+j/\log(\rho_b/\rho_{b+j}))^2\log\frac{\rho_b}{\rho_{b+j}}
=\log\frac{\rho_b}{\rho_{b+j}}+2j+
\frac{j^2}{\log(\rho_b/\rho_{b+j})}
\le V_*+2D+4/\delta+2,
\label{eq:rho-log-inequality-1}
\end{equation}
and
\begin{equation}
(1+j/\log(\rho_b/\rho_{b+j}))^2\log_+\left(\frac{\rho_b^{-1}}{1+j/\log(\rho_b/\rho_{b+j})}\right)
\le \frac{\rho_b^{-2}}{2e}\le C/\delta.
\label{eq:rho-log-inequality-2}
\end{equation}

The first bound also absorbs \((1+j/\log(\rho_b/\rho_{b+j}))^2\), because
\(\log(\rho_b/\rho_{b+j})\ge1\).
The \eqref{eq:rho-log-inequality-1} and \eqref{eq:rho-log-inequality-2}, together with the case
\(\log(\rho_b/\rho_{b+j})\le1\), imply
\begin{equation}\label{eq:hardy-Bplus-bound}
B_+\le C\bigl(\delta^{-1}+D+V_*\bigr).
\end{equation}
By reflection, the same bound holds for \(B_-\), and the lemma
follows.
\end{proof}

\subsection{Hypercontractivity and entropy factorization}

Write $\ell=2n$. Let $A_k(h)$ be the weighted count of nonnegative prefixes of length
$k$ ending at $h$, and $B_r(h)$ the corresponding count for the reversed,
sign flipped suffix, where $r=\ell-k$. The suffix coefficients are
$(-a_\ell,\ldots,-a_{k+1})$, still bounded by $H$. For a piece of length $s$ with coefficients $a_1,\ldots,a_s$,
the weighted count of nonnegative paths ending at height $h$
is $e^{\sum_{i=1}^s a_i}I_q$, where $q=(s-h)/2$
and $w_i=e^{-2a_i}$. The support of $H_k$ is
$\mathcal H_k=\{0\le h\le\min(k,r):h\equiv k\pmod 2\}$,
and for $h\in\mathcal H_k$,
\begin{equation}\label{eq:wmlsi-height-law}
 \rho_k(h):=\nu(H_k=h)
 =\frac{A_k(h)B_r(h)}{Z}.
\end{equation}

Applying~\eqref{eq:wmlsi-mason} to $A_k$ and $B_r$ gives
\[
 \log\frac{\rho_k(h)^2}
 {\rho_k(h-2)\rho_k(h+2)}
 \ge\frac1\ell,
 \qquad h-2,h,h+2\in\mathcal H_k.
\]

Since each path has weight in $[e^{-H\ell},e^{H\ell}]$
and $Z\le2^\ell e^{H\ell}$,
\[
 \rho_k(h)\ge\frac{e^{-H\ell}}{Z}
 \ge e^{-(\log2+2H)\ell},
 \qquad h\in\mathcal H_k.
\]
Applying Lemma~\ref{lem:wmlsi-hardy} with
$\delta=\ell^{-1}$ and $V_*\le(\log2+2H)\ell$,
we obtain
\begin{equation}\label{eq:wmlsi-height-metropolis}
 \Ent_{\rho_k}(v^2)\le C_H\ell
 \sum_{h,h+2\in\mathcal H_k}
 \min(\rho_k(h),\rho_k(h+2))(v(h+2)-v(h))^2.
\end{equation}



To compare the adjacent height variables \(H_k\) and \(H_{k+1}\),
define $(S_kv)(h')=\mathbb E_\nu[v(H_k)\mid H_{k+1}=h'].$ Let $T_k$ sample $H_{k+1}$ given $H_k$, then resample $H_k$ given
$H_{k+1}$. It is reversible for $\rho_k$ and moves by $0$ or $\pm2$. The conditional variance for \(v(H_k)\) given
\(H_{k+1}\) yields
\begin{equation}
\begin{aligned}
\mathcal E_{T_k}(v,v)
&=
\mathbb E_\nu\!\left[
\operatorname{Var}_\nu\!\left(v(H_k)\mid H_{k+1}\right)
\right]\\
&=
\sum_{h,h+2\in\mathcal H_k}
\rho_k(h)T_k(h,h+2)
\bigl(v(h+2)-v(h)\bigr)^2\\
&=
\|v\|_{2,\rho_k}^2
-
\|S_kv\|_{2,\rho_{k+1}}^2.
\end{aligned}
\label{eq:Dirichlet-form-decomposition}
\end{equation}

We claim that, whenever $\ell/3\le k\le2\ell/3$,
\[
 \rho_k(h)T_k(h,h+2)\ge c_H\min(\rho_k(h),\rho_k(h+2)).
\]
It suffices to bound either the forward or the reverse transition
probability below by a constant depending only on $H$.
Let $B_{r-1}$ refer to the remaining suffix. Then
\[
 T_k(h,h+2)=
 \frac1{1+e^{-2a_{k+1}}B_{r-1}(h-1)/B_{r-1}(h+1)}
 \frac1{1+e^{2a_{k+1}}A_k(h)/A_k(h+2)}.
\]
For $h\le\min(k,r)/2$, 
\eqref{eq:wmlsi-extension} gives respectively
\[
 \frac{B_{r-1}(h-1)}{B_{r-1}(h+1)}
       \le e^{2H}\frac{r+h}{r-h}\le3e^{2H},\qquad
 \frac{A_k(h)}{A_k(h+2)}
       \le e^{2H}\frac{k+h+2}{k-h}\le5e^{2H}.
\]
For the other edges, the reverse transition has the same two-factor
form, with ratios
\(B_{r-1}(h+3)/B_{r-1}(h+1)\) and
\(A_k(h+2)/A_k(h)\).

The lower bound of \eqref{eq:wmlsi-extension} gives
\[
 \frac{B_{r-1}(h+3)}{B_{r-1}(h+1)}
 \le e^{2H}\frac{r}{h+2},
 \qquad
 \frac{A_k(h+2)}{A_k(h)}
 \le4e^{2H}\frac{k}{h+2}.
\]

For \(h\le\min(k,r)/2\), $T_k(h,h+2)\ge c_H$ for a constant \(c_H>0\) depending only on \(H\). For the
complementary edges, $T_k(h+2,h)\ge c_H.$ Since \(T_k\) is reversible with respect to \(\rho_k\),
\[
\rho_k(h)T_k(h,h+2)
=
\rho_k(h+2)T_k(h+2,h).
\]
Consequently, for every \(h\) with \(h,h+2\in\mathcal H_k\),
\begin{equation}\label{eq:wmlsi-channel-conductance}
\rho_k(h)T_k(h,h+2)
\ge
c_H\min\{\rho_k(h),\rho_k(h+2)\}.
\end{equation}

Combining \eqref{eq:wmlsi-channel-conductance} with \eqref{eq:wmlsi-height-metropolis} and \eqref{eq:Dirichlet-form-decomposition} gives
\[
\begin{aligned}
\operatorname{Ent}_{\rho_k}(v^2)
&\le
C_H\ell
\sum_{h,h+2\in\mathcal H_k}
\min\{\rho_k(h),\rho_k(h+2)\}
\bigl(v(h+2)-v(h)\bigr)^2\\
&\le
\frac{C_H}{c_H}\ell\,\mathcal E_{T_k}(v,v)\\
&=
\frac{C_H}{c_H}\ell
\bigl(
\|v\|_{2,\rho_k}^2
-
\|S_kv\|_{2,\rho_{k+1}}^2
\bigr).
\end{aligned}
\]
After enlarging \(C_H\), 
\begin{equation}\label{eq:wmlsi-channel-lsi}
\operatorname{Ent}_{\rho_k}(v^2)
\le
C_H\ell\,
\bigl(
\|v\|_{2,\rho_k}^2
-
\|S_kv\|_{2,\rho_{k+1}}^2
\bigr),
\qquad
\ell/3\le k\le2\ell/3.
\end{equation}

For any probability measure $\rho$ and $1\le p<2$, Jensen's inequality
under $v^2\rho/\rho(v^2)$ gives
\[
 \|v\|_2^2-\|v\|_p^2\le\frac{2-p}{p}\Ent_\rho(v^2).
\]
Taking $p=\frac{2C_H\ell}{C_H\ell+1}$ in
\eqref{eq:wmlsi-channel-lsi} gives
$\|S_kv\|_2\le\|v\|_p$. By conditional Jensen's inequality, for $b\ge1$,
\[
 \|S_kv\|_{2b}
 \le\|S_k(|v|^b)\|_2^{1/b}
 \le\|v\|_{pb}.
\]
Since the two portions of the path on either side of $k$
are conditionally independent given $H_k$,
$(H_k)_{k=0}^{\ell}$ is a Markov chain. For $i<j$,
the Markov property gives
\[
 \mathbb E_\nu[v(H_i)\mid H_j=h]
 =(S_{j-1}\cdots S_i v)(h).
\]



Set \(k_-=\lfloor2n/3\rfloor\) and \(k_+=2n-k_-\). Applying \eqref{eq:wmlsi-channel-lsi} over the at least \(\ell/6\) steps
from \(n\) to \(k_+\) gives
\[
 \|S_{k_+-1}\cdots S_n\|_{2\to Q_0}\le1, 
\]
where $Q_0=2e^{1/[6(C_H+1)]}>2.$ Indeed, $\log\left(1+\frac1{C_H\ell}\right)
\ge \frac1{C_H\ell+1}.$ Reversal and sign change replace the suffix coefficients by
\((-a_\ell,\ldots,-a_{k+1})\), so they still satisfy
\(|a_i|\le H\), and the corresponding weights remain in
\([e^{-2H},e^{2H}]\). Conditional expectation in the reverse
direction is the adjoint.
Applying the same argument backwards and taking adjoints gives $\|S_{n-1}\cdots S_{k_-}\|_{p_0\to2}\le1,$ with $p_0=\frac{Q_0}{Q_0-1}<2.$ Combining the two halves and using Hölder's inequality yields
\begin{equation}\label{eq:wmlsi-two-height-holder}
 \mathbb E_\nu[g(H_{k_-})h(H_{k_+})]
 \le\|g\|_{p_0}\|h\|_{p_0}.
\end{equation}

Normalize \(\nu(f)=1\), and apply
\eqref{eq:wmlsi-two-height-holder} to $g=\bigl(\mathbb E_\nu[f\mid H_{k_-}]\bigr)^{1/p_0},$ and $h=\bigl(\mathbb E_\nu[f\mid H_{k_+}]\bigr)^{1/p_0}.$ \eqref{eq:wmlsi-two-height-holder} yields
\[
\begin{aligned}
\operatorname{Ent}_\nu(f)
&\ge
\frac1{p_0}\,
\nu\!\left[
f\left(
\log\mathbb E_\nu[f\mid H_{k_-}]
+
\log\mathbb E_\nu[f\mid H_{k_+}]
\right)
\right]\\
&=
\frac{
\operatorname{Ent}_\nu\!\left(\mathbb E_\nu[f\mid H_{k_-}]\right)
+
\operatorname{Ent}_\nu\!\left(\mathbb E_\nu[f\mid H_{k_+}]\right)
}{p_0}.
\end{aligned}
\]

Rearranging gives,
\begin{equation}\label{eq:wmlsi-factorization}
\operatorname{Ent}_\nu(f)
\le
(2-p_0)^{-1}\sum_{k\in\{k_-,k_+\}}
\left[
\operatorname{Ent}_\nu(f)
-
\operatorname{Ent}_\nu\!\left(\mathbb E_\nu[f\mid H_k]\right)
\right].
\end{equation}


\subsection{Conditioning on one height}

Identify a path $x$ with its up-step set $B(x)$ and consider the families $U_T=\{x:T\subset B(x)\},$ with $|T|=n-1,$ and $V_S=\{x:B(x)\subset S\},$ with $|S|=n+1.$  Count the two kinds separately, even when
they contain the same paths, and let
\[
 \Phi_3^W(f)=\sum_{F:\,|F|>n/3}\EE_F^W(f),
\]
where the sum includes families of either kind. For either
$k\in\{k_-,k_+\}$, we will prove
\begin{equation}\label{eq:wmlsi-conditional-fibres}
 \Ent_\nu(f)-\Ent_\nu(\mathbb E_\nu[f\mid H_k])\le\Phi_3^W(f)/Z.
\end{equation}

Condition on $H_k=h$. Let $L,R$ be the down sets of the left path
and of the reversed, sign-flipped right path. The sizes are
$(k-h)/2$ and $(r-h)/2$, respectively.
For admissible down sets $I$ and $J$, using the respective
coefficients of the two pieces in the product weights, we have
\[
\nu(L=I,R=J\mid H_k=h)
=
\frac{e^{\sum_{i=1}^{k}a_i}w(I)}{A_k(h)}
\frac{e^{-\sum_{i=k+1}^{\ell}a_i}w(J)}{B_r(h)}.
\]

Entropy tensorization gives
\[
 \Ent(f\mid H_k=h)
 \le \mathbb E_R[\Ent_L(f(L,R))]
       +\mathbb E_L[\Ent_R(f(L,R))],
\]
where every expectation and entropy uses these conditional laws.
Apply \eqref{eq:entropy-difference-decomposition} to each half with the other fixed.
Multiplication by $\nu(H_k=h)=A_k(h)B_r(h)/Z$ cancels the conditional
normalizations: each resulting family contributes $\EE_F^W(f)/Z$. To enlarge these families, if \(L'\) remains after removing a
down-step from \(L\), keep \(R\) fixed and set $S=([k]\setminus L')\cup\{\ell+1-j:j\in R\},$ with $|S|=n+1.$ 

The family \(V_S\) contains all the original extensions
\((L'\cup\{a\},R)\). It also contains
\((L',R\setminus\{b\})\) for each \(b\in R\): removing a down-step
raises that half-path, so it remains nonnegative, and both half-paths
now end at height \(h+2\).

Extend \(L'\) to a basis of rank \(\lfloor k/2\rfloor\). Its unused
elements supply at least
\((\lfloor k/2\rfloor-(k-h)/2+1)\) local extensions, whence
\[
 |V_S|
 \ge
 \lfloor k/2\rfloor-\frac{k-h}{2}+1+\frac{r-h}{2}
 =
 \lfloor r/2\rfloor+1.
\]

If instead a down-step is removed from \(R\), leaving \(R'\), keep
\(L\) fixed and set $T=([k]\setminus L)\cup\{\ell+1-j:j\in R'\},$ with $|T|=n-1.$ The family \(U_T\) contains the original extensions and the
\((k-h)/2\) additional paths
\((L\setminus\{b\},R')\), for \(b\in L\), so
\[
 |U_T|\ge\lfloor k/2\rfloor+1.
\]

For $k\in\{k_-,k_+\}$, both $|V_S|$ and $|U_T|$ exceed $n/3$.
For fixed $k$, the labels $S$ and $T$ uniquely determine
$(L',R,h)$ and $(L,R',h)$, respectively.
Enlarging the families using \eqref{eq:wmlsi-family-variational}
and summing over $h$ yields \eqref{eq:wmlsi-conditional-fibres}. Together with \eqref{eq:wmlsi-factorization}, 
\begin{equation}\label{eq:wmlsi-large-fibre-ent}
 \Ent_\nu(f)\le\frac{2(2-p_0)^{-1}}Z\Phi_3^W(f).
\end{equation}


Applied to weights \(W(x)/W(F)\), Jensen's
inequality for \(\log\) gives
\[
 \EE_F^W(f)\le\sum_{\{x,y\}\subset F}
 \frac{W(x)W(y)}{W(F)}
 \bigl(f(x)-f(y)\bigr)
 \bigl(\log f(x)-\log f(y)\bigr).
\]

Any two paths in \(F\) differ by one legal exchange, and their weights
have ratio at most \(e^{4H}\). If \(|F|>n/3\), then
\[
 \frac{W(x)W(y)}{W(F)}
 \le\frac{3e^{4H}}n\min(W(x),W(y)).
\]

Each legal exchange \(x\sim y\) lies in exactly 
\(U_{B(x)\cap B(y)}\) and \(V_{B(x)\cup B(y)}\). Hence
\[
\Phi_3^W(f)/Z\le6e^{4H}\II_M(f)/n.
\]

\eqref{eq:wmlsi-large-fibre-ent} proves Theorem~\ref{thm:wmlsi-main} for
\(n\ge3\) with \(\beta_H=(12(2-p_0)^{-1}e^{4H})^{-1}\).

For \(n=2\) the state space is one edge, and the same application of
Jensen's inequality gives \(\II_M(f)\ge\Ent_\nu(f)\); decrease
\(\beta_H\) to at most \(1/2\).

Finally,
\[
2\nu(x)\nu(y)/(\nu(x)+\nu(y))
\ge\min(\nu(x),\nu(y)),
\]
so the same bound holds for \(L\).

\section{Proof of Lemma~\ref{lem:preliminary-fluctuations}}\label{sec:interval-bounds}

We prove Lemma~\ref{lem:preliminary-fluctuations},
\eqref{eq:foundation-scalar-bounds}, and
\eqref{eq:input-FD}, using the notation of Section~\ref{sec:inputs}.

\subsection{Comparing two component partitions}

Write pair \(j\) for the two coordinates \(\{2j-1,2j\}\),
\(1\le j\le m\). Let \(\mathcal P,\mathcal Q\) be interval
partitions of the pair indices \(\{1,\ldots,m\}\). For
\(\mathcal R\in\{\mathcal P,\mathcal Q\}\), if \((a,b]\) is a block
of \(\mathcal R\), define, for \(i\in(a,b]\), $D_{\mathcal R}(i):=m-b+a,$ $b_{\mathcal R}(i):=m-a-b.$ The same values are assigned to the two original coordinates
belonging to pair \(i\). We claim
\begin{equation}\label{eq:foundation-partition}
 D_{\mathcal P}\cdot D_{\mathcal Q}
 \le3b_{\mathcal P}\cdot b_{\mathcal Q}.
\end{equation}

To prove \eqref{eq:foundation-partition}, regard \(D_{\mathcal P}\) and
\(b_{\mathcal P}\) as step functions on $[0,m]$,
and let $I_{\mathcal P}(s,t)$ indicate that $s,t$ lie in different blocks.
Then
\[
 D_{\mathcal P}(s)=\int I_{\mathcal P}(s,t)\,dt,
 \quad \text{and} \quad b_{\mathcal P}(s)=\int\operatorname{sgn}(t-s)
                                      I_{\mathcal P}(s,t)\,dt.
\]

So
\[
D_{\mathcal P}\cdot D_{\mathcal Q}
=
\int_{[0,m]^3}
I_{\mathcal P}(s,t)I_{\mathcal Q}(s,u)
\,ds\,dt\,du,
\]
whereas
\[
b_{\mathcal P}\cdot b_{\mathcal Q}
=
\int_{[0,m]^3}
\operatorname{sgn}(t-s)\operatorname{sgn}(u-s)
I_{\mathcal P}(s,t)I_{\mathcal Q}(s,u)
\,ds\,dt\,du.
\]

For $x<y<z$, summing the triple
integrands over the six orders gives \[
\begin{aligned}
E+F
={}&
I_{\mathcal P}(x,y)I_{\mathcal Q}(x,z)
+I_{\mathcal P}(x,z)I_{\mathcal Q}(x,y)\\
&\quad
+I_{\mathcal P}(x,z)I_{\mathcal Q}(y,z)
+I_{\mathcal P}(y,z)I_{\mathcal Q}(x,z)\\
&\quad
+I_{\mathcal P}(x,y)I_{\mathcal Q}(y,z)
+I_{\mathcal P}(y,z)I_{\mathcal Q}(x,y),
\end{aligned}
\]
and
\[
\begin{aligned}
E-F
={}&
I_{\mathcal P}(x,y)I_{\mathcal Q}(x,z)
+I_{\mathcal P}(x,z)I_{\mathcal Q}(x,y)\\
&\quad
+I_{\mathcal P}(x,z)I_{\mathcal Q}(y,z)
+I_{\mathcal P}(y,z)I_{\mathcal Q}(x,z)\\
&\quad
-I_{\mathcal P}(x,y)I_{\mathcal Q}(y,z)
-I_{\mathcal P}(y,z)I_{\mathcal Q}(x,y).
\end{aligned}
\]

For an interval partition, separation across either subinterval implies separation across the whole interval. Hence $I_{\mathcal P}(x,z)
\ge I_{\mathcal P}(x,y),\,
I_{\mathcal P}(y,z),$ and $I_{\mathcal Q}(x,z)
\ge I_{\mathcal Q}(x,y),\,
I_{\mathcal Q}(y,z).$
Therefore
\[
\begin{aligned}
& I_{\mathcal P}(x,y)I_{\mathcal Q}(x,z)
+I_{\mathcal P}(x,z)I_{\mathcal Q}(y,z)
\ge
2I_{\mathcal P}(x,y)I_{\mathcal Q}(y,z),\\
& I_{\mathcal P}(x,z)I_{\mathcal Q}(x,y)
+I_{\mathcal P}(y,z)I_{\mathcal Q}(x,z)
\ge
2I_{\mathcal P}(y,z)I_{\mathcal Q}(x,y).
\end{aligned}
\]
Thus \(E\ge 2F\), and consequently
\begin{equation}
E+F \le 3(E-F).
\label{eq:inequality}
\end{equation}
Integrating \eqref{eq:inequality} over \(0\le x<y<z\le m\) yields \eqref{eq:foundation-partition}

Integrating \eqref{eq:foundation-partition} in one or both time variables gives $\|J_t\|^2\le3\|A_t\|^2$, $\|R_t\|^2\le12\|A_t\|^2,$ and
\begin{equation}
D(X_t)\cdot|R_t|\le6b(X_t)\cdot A_t.
\label{eq:foundation-current-comparison}
\end{equation}

\subsection{Sums against monotone vectors}

We next bound the \(c\cdot z\) and \((u+v)\cdot z\)
in terms of the initial and terminal interval sums $S_{\{1,\ldots,k\}}(z)$ and $S_{\{N-k+1,\ldots,N\}}(z).$ Group the possible lengths into
$I_0=\{1\}$ and $I_j=(2^{j-1},2^j]\cap[1,N]$, omitting empty sets, and let
\[
 \mathscr S(z)^2=\sum_j\max_{k\in I_j}\frac{|\sum_{i\le k}z_i|^2}{k}
 +\sum_j\max_{k\in I_j}\frac{|\sum_{i>N-k}z_i|^2}{k}.
\]

Write
\(u=\sum_{k=1}^{N}t_k\mathbf 1_{[1,k]}\) with \(t_k\ge0\), and set
\(s_j=\sum_{k\in I_j}t_k\sqrt{k}\). If \(k,\ell\) is in the same \(I_j\), then $\min(k,\ell)\ge 2^{-1/2}\sqrt{k\ell}$ we have $\|u\|^2\ge 2^{-1/2}\sum_j s_j^2$ and
\[
|u\cdot z|
\le
\sum_j s_j
\max_{k\in I_j}
\frac{\left|\sum_{i\le k}z_i\right|}{\sqrt{k}}.
\]
Cauchy--Schwarz therefore gives $|u\cdot z|\le C \mathscr S(z)\|u\|.$  Reversing the coordinates gives $|v\cdot z|\le C \mathscr S(z)\|v\|.$
Now let \(c\) be decreasing and write
\(c=c_+-c_-\), where \(c_+=\max(c,0)\) and
\(c_-=\max(-c,0)\), with the maxima taken coordinatewise.
Then \(c_+\) is nonnegative and decreasing, \(c_-\) is nonnegative
and increasing, and their supports are disjoint. Hence
\[
|c\cdot z|
\le |c_+\cdot z|+|c_-\cdot z|
\le C\mathscr S(z)(\|c_+\|+\|c_-\|)
\le C\mathscr S(z)\|c\|.
\]
Similarly, if \(u\) is nonnegative and decreasing and \(v\) is
nonnegative and increasing, then
\[
|(u+v)\cdot z|
\le |u\cdot z|+|v\cdot z|
\le C\mathscr S(z)(\|u\|+\|v\|)
\le C\mathscr S(z)\|u+v\|.
\]
Thus, for decreasing \(c\), and for nonnegative \(u,v\) with \(u\)
decreasing and \(v\) increasing,
\begin{equation}\label{eq:foundation-spatial-duality}
 |c\cdot z|\le C\mathscr S(z)\|c\|,
 \qquad |(u+v)\cdot z|\le C\mathscr S(z)\|u+v\|.
\end{equation}

Assume that $\E Z=0$, $\operatorname{Cov}(Z)\preceq v_0 I$,
and let $a$ be deterministic with $|a_i|\le1$.
Fix an interval $I$. For every interval $K\subseteq I$,
\[
 \E\left|\sum_{i\in K}a_iZ_i\right|^2
 \le v_0\sum_{i\in K}a_i^2
 \le v_0|K|.
\]
The maximal inequality of M\'oricz
\cite[Theorem~3]{Moricz1976} therefore yields
\begin{equation}\label{eq:foundation-maximal}
 \E\max_{J\text{ a prefix of }I}
 \left|\sum_{i\in J}a_iZ_i\right|^2
 \le Cv_0|I|\log^2(|I|+1).
\end{equation}

%
%

Applying \eqref{eq:foundation-maximal} up to length
$\min(2^j,N)$ and summing over $j$ gives
\begin{equation}
 \E\mathscr S(a\odot Z)^2\le Cv_0\log^3(N+2),
 \qquad
 \E\mathscr S(a\odot\mathcal M_t)^2\le Cv(t)\log^3(N+2).
 \label{eq:foundation-martingale-S}
\end{equation}

On successive components, $D=(m-b)+a$ is a sum of nonnegative decreasing
and increasing vectors. The same is true of $J_t$, so
\begin{equation}\label{eq:foundation-J-duality}
 |J_t\cdot z|\le C\mathscr S(z)\|J_t\|.
\end{equation}
We now prove \eqref{eq:foundation-regulator-energy}. By \eqref{eq:foundation-decomposition},
\[
X_t=e^{-Nt}\sigma+\mathcal M_t+R_t
=e^{-Nt}\sigma+\mathcal M_t+A_t+(R_t-A_t).
\]
Since \(b(X_t)\cdot X_t=0\), we obtain
\[
(A_t+\mathcal M_t)\cdot b(X_t)
=
-\bigl[e^{-Nt}\sigma+(R_t-A_t)\bigr]\cdot b(X_t)
\le0,
\]
%
%
%
%
%
%
%
%
%
%
%
%
%
%
Using $dA_t=(b(X_t)-NA_t)\,dt,$ $d\mathcal M_t=-N\mathcal M_t\,dt+dM_t,$ the product rule produces the stochastic integral $2\int_0^t A_s\cdot dM_s.$ Since \(A_s\) is bounded and predictable on every fixed time
interval, this stochastic integral has mean zero. Taking expectations
therefore gives
\[
\left(\frac{d}{dt}+2N\right)
\E\bigl[\|A_t\|^2+2\mathcal M_t\cdot A_t\bigr]
=
2\E\bigl[(A_t+\mathcal M_t)\cdot b(X_t)\bigr]
\le0.
\]

$\E\bigl[\|A_t\|^2+2\mathcal M_t\cdot A_t\bigr]$ vanishes at \(t=0\), since \(A_0=\mathcal M_0=0\). Hence it is
nonpositive for every \(t\), and therefore
\[
\frac12\E\|A_t\|^2
\le
-\E[\mathcal M_t\cdot A_t].
\]
Applying \eqref{eq:foundation-spatial-duality} and then Cauchy--Schwarz gives
\[
-\E[\mathcal M_t\cdot A_t]
\le
C\Bigl(
\E\mathscr S(\mathcal M_t)^2\,
\E\|A_t\|^2
\Bigr)^{1/2}.
\]

Since the component partition \(\mathcal P_t\) is random,
we need to improve it such that holds simultaneously for every
interval partition of \(\{1,\ldots,N\}\). Let \(Q\) be the
smallest power of two such that \(N\le Q<2N\), extend \(z\) by zero
on \(\{N+1,\ldots,Q\}\), and let \(\mathscr D_Q\) denote the
collection of all dyadic subintervals of \([1,Q]\). For
\(I\in\mathscr D_Q\), define $U_I(z):=\max_{\substack{J\subseteq I\\ J\text{ an interval}}}
|S_J(z)|,$ and $\mathscr Q(z):=\sum_{I\in\mathscr D_Q}U_I(z)^2.$

%
%
%
%

An interval sum is a difference of two prefix sums. Thus
\eqref{eq:foundation-maximal}, summed over scales, together with $U_I(a\odot R)^2\le |I|\sum_{i\in I}R_i^2$ give
\[
 \E\mathscr Q(a\odot\mathcal M_t)\le CNv(t)\log^3(N+2),
 \qquad \mathscr Q(a\odot R_t)\le4N\|R_t\|^2.
\]
Consequently,
\begin{equation}\label{eq:foundation-Q-moment}
 \E\mathscr Q(a\odot Z_t^{\mathrm p})\le CNv(t)\log^3(N+2).
\end{equation}

For any interval partition $\mathcal P$, assign each block of length
at least two to the smallest dyadic interval containing it. The block
crosses that interval's midpoint, and two disjoint blocks cannot cross
the same midpoint. Splitting each block there, treating singletons
separately, and using
$(u+v)^2\le2u^2+2v^2$ therefore gives
\[
 \sum_{I\in\mathcal P}S_I(z)^2\le2\mathscr Q(z).
\]
Next expand the expression from \eqref{eq:preliminary-T-definition}:
\[
 \mathcal T_{\mathcal P}(z)=\sum_IS_I(\sigma\odot z)S_I(z)
 +2\sum_{i<j:\,i,j\text{ in distinct blocks}}z_i\sigma_jz_j.
\]
Group the second sum by the smallest dyadic interval $I$ containing
$i,j$. Let $I_-,I_+$ be its left and right halves. At most one partition
block crosses their boundary; write $J_-,J_+$ for its two intersections,
or take both empty.
The group equals
\[
 S_{I_-}(z)S_{I_+}(\sigma\odot z)
          -S_{J_-}(z)S_{J_+}(\sigma\odot z).
\]
Bounding products by half the sum of squares proves
$|\mathcal T_{\mathcal P}(z)|\le C[\mathscr Q(z)+\mathscr Q(\sigma\odot z)]$.
Together with \eqref{eq:foundation-Q-moment}, then we have
\begin{align}
 \E\sum_{I\in\mathcal P}S_I(a\odot Z_t^{\mathrm p})^2
 &\le CNv(t)\log^3(N+2),\label{eq:foundation-partition-square}\\
 \E|\mathcal T_{\mathcal P}(Z_t^{\mathrm p})|
 &\le CNv(t)\log^3(N+2).\label{eq:foundation-T-bound}
\end{align}

Taking \(\mathcal P=\mathcal P_t\) and \(a=\sigma\) in
\eqref{eq:foundation-partition-square} gives
\[
\mathbb E\sum_{I\in\mathcal P_t}\delta_I^2
\le CNv(t)\log^3(N+2).
\]
Applying the same estimate to the trivial one block partition
\(\mathcal P_0=\{[1,N]\}\) gives
\[
\mathbb E\delta^2
=
\mathbb E S_{[1,N]}(\sigma\odot Z_t^p)^2
\le CNv(t)\log^3(N+2).
\]
Together with \eqref{eq:foundation-T-bound}, this proves \eqref{eq:input-moments}.

Finally, the same estimates give \eqref{eq:foundation-scalar-bounds}.
For example,
\[
 |\E[(\sigma\odot\mathcal M_t)\cdot J_t]|
 \le C\bigl(\E\mathscr S(\sigma\odot\mathcal M_t)^2
                                  \E\|J_t\|^2\bigr)^{1/2}
 \le Cv(t)\log^3(N+2).
\]
Apply the same argument to $\E[\mathcal M_t\cdot A_t]$, and use
\eqref{eq:foundation-regulator-energy} for the term $3\E\|A_t\|^2$
in $F_D(t)$.

It remains to prove the inequality in \eqref{eq:input-FD}.
By the component definition, $D_i(X_t)=m-b+a\ge0$ on each component.
Thus $D(X_t)$ is coordinatewise nonnegative, and the pathwise comparison
\eqref{eq:foundation-current-comparison} gives
\[
 D(X_t)\cdot(\sigma\odot R_t)
 \le D(X_t)\cdot|R_t|
 \le 6b(X_t)\cdot A_t.
\]
Using $Z_t^{\mathrm p}=\mathcal M_t+R_t$, we therefore obtain
\begin{align*}
 \E[D(X_t)\cdot(\sigma\odot Z_t^{\mathrm p})]
 &\le \E[(\sigma\odot\mathcal M_t)\cdot D(X_t)]
       +6\E[A_t\cdot b(X_t)]\\
 &=F_D'(t)+2NF_D(t),
\end{align*}
where the last equality is the \eqref{eq:FD-evolution}. This completes the proof of the deferred estimates in
\eqref{eq:foundation-scalar-bounds} and \eqref{eq:input-FD}.


\begin{thebibliography}{99}
\raggedright

\bibitem{mason}
N. Anari, K. Liu, S. Oveis Gharan and C. Vinzant,
\emph{Log-Concave Polynomials III: Mason's Ultra-Log-Concavity Conjecture
for Independent Sets of Matroids}.
Theorem 4.1 and Lemma 2.2.
\url{https://arxiv.org/abs/1811.01600}.

\bibitem{anari-tight}
N. Anari, K. Liu, S. Oveis Gharan, C. Vinzant and T.-D. Vuong,
\emph{Log-concave polynomials IV: approximate exchange, tight mixing times,
and near-optimal sampling of forests},
in \emph{Proceedings of the 53rd Annual ACM SIGACT Symposium on Theory
of Computing} (STOC 2021), pp.408--420.
\href{https://arxiv.org/abs/2004.07220}{arXiv:2004.07220}.

\bibitem{dyck-candidate}
\emph{Random transpositions on Dyck paths mix in order $n\log n$},
GitHub repository,
version \texttt{0.1.0-candidate}, 6 September 2026.
\url{https://github.com/ipitchford/dyck-transpositions-n-log-n}.


\bibitem{ardila}
F. Ardila,
\emph{The Catalan matroid},
J. Combin. Theory Ser. A \textbf{104} (2003), 49--62.
\href{https://doi.org/10.1016/S0097-3165(03)00121-3}{doi:10.1016/S0097-3165(03)00121-3}.

\bibitem{barthe-roberto}
F. Barthe and C. Roberto,
\emph{Sobolev inequalities for probability measures on the real line},
Studia Mathematica \textbf{159} (2003), 481--497.
Theorem 3 (upper-bound proof, pp.486--487).
\url{https://doi.org/10.4064/sm159-3-9}.

\bibitem{bobkov-tetali}
S. G. Bobkov and P. Tetali,
\emph{Modified logarithmic Sobolev inequalities in discrete settings},
J. Theoret. Probab. \textbf{19} (2006), 289--336.
\href{https://doi.org/10.1007/s10959-006-0016-3}{doi:10.1007/s10959-006-0016-3}.

\bibitem{ChenSaloffCoste2013}
G.-Y.~Chen and L.~Saloff-Coste,
Comparison of cutoffs between lazy walks and Markovian semigroups,
J. Appl. Probab. \textbf{50} (2013), 943--959.



\bibitem{cp-censoring}
Y. Chen and Y. Peres,
Mixing time under monotone censoring,
arXiv:2609.16515, 2026.

\bibitem{cty}
E. Cohen, P. Tetali and D. Yeliussizov,
\emph{Lattice path matroids: negative correlation and fast mixing},
preprint (2015).
\href{https://arxiv.org/abs/1505.06710}{arXiv:1505.06710}.

\bibitem{cohen-thesis}
E. Cohen,
\emph{Problems in Catalan Mixing and Matchings in Regular Hypergraphs},
Ph.D. thesis, Georgia Institute of Technology, 2016.
\url{https://aco.gatech.edu/sites/default/files/documents/cohen-thesis.pdf}.

\bibitem{cgm}
M. Cryan, H. Guo and G. Mousa,
\emph{Modified log-Sobolev inequalities for strongly log-concave distributions},
Annals of Probability \textbf{49} (2021), 506--525.
Lemma 11 and its deletion-process interpretation.
\url{https://arxiv.org/abs/1903.06081}.


\bibitem{dm14}
J. Ding and E. Mossel,
Mixing under monotone censoring,
Electron. Commun. Probab. 19 (2014), no. 46, 1--6.

\bibitem{lpw}
D. A. Levin and Y. Peres, with contributions by E. L. Wilmer,
\emph{Markov Chains and Mixing Times}, second edition,
Amer. Math. Soc., Providence, RI, 2017.
\url{https://pages.uoregon.edu/dlevin/MARKOV/markovmixing.pdf}.

\bibitem{js02}
M. Jerrum and J.-B. Son,
Spectral gap and log-Sobolev constant for balanced matroids,
Proceedings of the 43rd IEEE Symposium on Foundations of
Computer Science (FOCS), 2002, 721--729.
\url{https://doi.org/10.1109/SFCS.2002.1181997}.

\bibitem{lacoin}
H. Lacoin,
Mixing time and cutoff for the adjacent transposition
shuffle and the simple exclusion,
Ann. Probab. 44 (2016), 1426--1487.

\bibitem{mcshine-tetali}
L. McShine and P. Tetali,
\emph{On the mixing time of the triangulation walk and other Catalan structures},
in \emph{Randomization Methods in Algorithm Design},
DIMACS Ser. Discrete Math. Theoret. Comput. Sci. \textbf{43},
Amer. Math. Soc., Providence, RI, 1999, pp.147--160.
\href{https://doi.org/10.1090/dimacs/043/09}{doi:10.1090/dimacs/043/09}.

\bibitem{Moricz1976}
F.~M\'oricz,
Moment inequalities and the strong laws of large numbers,
Z. Wahrscheinlichkeitstheorie verw. Gebiete
\textbf{35} (1976), 299--314.

\bibitem{NT26}
G. Najmias and P. Tetali,
\emph{Mixing Time of a Random Transpositions Chain on Dyck Paths},
arXiv:2612.13484v1, 2026.
\url{https://arxiv.org/abs/2612.13484v1}.

\bibitem{SoloffGuntuboyinaPitman2019}
J.~A.~Soloff, A.~Guntuboyina and J.~Pitman,
Distribution-free properties of isotonic regression,
Electron. J. Stat. \textbf{13} (2019), 3243--3253.

\bibitem{teschl2012}
G. Teschl,
\textit{Ordinary Differential Equations and Dynamical Systems},
Graduate Studies in Mathematics, vol.~140,
American Mathematical Society, Providence, RI, 2012.

\bibitem{wilson}
D. B. Wilson,
\emph{Mixing times of lozenge tiling and card shuffling Markov chains},
Ann. Appl. Probab. \textbf{14} (2004), 274--325.
\href{https://doi.org/10.1214/aoap/1075828054}{doi:10.1214/aoap/1075828054}.

\bibitem{yang}
S. Yang,
Cutoff for polymer pinning dynamics in the repulsive phase,
Ann. Inst. Henri Poincar\'e Probab. Stat. 57 (2021),
1306--1335.
\end{thebibliography}
\end{document}